\documentclass[reqno, a4paper]{amsart}

\usepackage[T1]{fontenc}
\usepackage[utf8]{inputenc}
\usepackage[british]{babel}
\usepackage{enumitem}
\usepackage{amssymb, amsthm, amsmath}
\usepackage{mathbbol}
\usepackage{calrsfs}
\usepackage{xcolor}
\usepackage{tikz-cd}
\usepackage{mathtools}
\usepackage[colorlinks, citecolor=blue]{hyperref}
\usepackage{mathabx}

\mathtoolsset{mathic}
\allowdisplaybreaks

\theoremstyle{plain}
\newtheorem{lemma}[subsection]{Lemma}

\newtheorem{theorem}[subsection]{Theorem}
\newtheorem*{theorem*}{Theorem}
\newtheorem*{corollary*}{Corollary}
\newtheorem{corollary}[subsection]{Corollary}
\theoremstyle{remark}
\newtheorem{example}[subsection]{Example}
\newtheorem{remark}[subsection]{Remark}
\theoremstyle{definition}
\newtheorem{definition}[subsection]{Definition}

\setlist[enumerate,1]{label=\textnormal{(\arabic*)}}
\newlist{tfae}{enumerate}{1}
\setlist[tfae]{label=\textnormal{(\roman*)}}

\makeatletter
\newcommand*{\comment}[4][]{%
\@ifundefined{c@#2}{\newcounter{#2}}{}%
\begingroup
\ifblank{#1}{%
	\newcommand*{\header}{\csname the#2\endcsname}%
}{%
	\newcommand*{\header}{(#1\csname the#2\endcsname)}%
}%
\addtocounter{#2}{1}%
\textnormal{\textcolor{#3}{\header.[#4\@]}}%
\endgroup
}
\makeatother

\newcommand*{\CondName}[1]{\textrm{(#1)}}
\newcommand*{\LACC}{\CondName{LACC}}
\newcommand{\defn}{\textbf}

\newcommand{\C}{\ensuremath{\mathcal{C}}}
\newcommand{\X}{\ensuremath{\mathcal{X}}}
\newcommand{\Ab}{\ensuremath{\mathsf{Ab}}}
\newcommand{\Act}{\ensuremath{\mathsf{Act}}}
\newcommand{\Ex}{\ensuremath{\mathsf{Ex}}}
\newcommand{\Gp}{\ensuremath{\mathsf{Gp}}}

\newcommand{\Set}{\ensuremath{\mathsf{Set}}}
\newcommand{\SolGp}{\ensuremath{\mathsf{SolGp}}}
\newcommand{\SpEx}{\ensuremath{\mathsf{SpEx}}}
\newcommand{\Top}{\ensuremath{\mathsf{Top}}}

\renewcommand{\k}{\mathbb{k}}
\newcommand{\Z}{\ensuremath{\mathbb{Z}}}

\DeclareMathOperator{\Hom}{Hom}
\DeclareMathOperator{\Ker}{Ker}
\DeclareMathOperator{\op}{op}
\newcommand{\eval}{\mathrm{ev}}
\newcommand{\diag}{\Delta}
\newcommand{\inv}{i}
\newcommand{\bang}{\mathord{!}}

\DeclareFontFamily{U}{wncyr}{}
\DeclareFontShape{U}{wncyr}{m}{n}{<->wncyr10}{}
\newcommand{\hsmash}{\mathord{\text{\usefont{U}{wncyr}{m}{n}b}}}

\newcommand{\cosmash}{\ensuremath{\diamond}}

\newcommand{\rker}{\mathrel{\tikz[baseline=-0.7ex] \draw[{Triangle[reversed,open]}->] (0,0) -- (1.2em,0);}}
\newcommand{\rcoker}{\mathrel{\tikz[baseline=-0.7ex] \draw[-{Triangle[open]}] (0,0) -- (1.2em,0);}}
\newcommand{\ltail}{\mathrel{\tikz[baseline=-0.7ex] \draw[<-<] (0,0) -- (1.2em,0);}}
\newcommand{\rtail}{\mathrel{\tikz[baseline=-0.7ex] \draw[>->] (0,0) -- (1.2em,0);}}
\newcommand{\Splitepi}{\mathrel{\substack{\rcoker\\[-0.3ex]
			\ltail}}}

\begin{document}

\title[When the half-smash product is closed]{When the half-smash product is closed}
\author{Lennert De Baecke}
\author{Tim Van~der Linden}

\email[L.~De Baecke]{Lennert.Jan.G.De.Baecke@vub.be}
\email[T.~Van~der Linden]{tim.vanderlinden@uclouvain.be}
\email[T.~Van~der Linden]{tim.van.der.linden@vub.be}

\address[Lennert De Baecke, Tim Van der Linden]{Mathematics \& Data Science, Vrije Universiteit Brussel, Pleinlaan 2, B--1050 Brussel, Belgium}

\address[Lennert De Baecke, Tim Van der Linden]{Institut de Recherche en Math\'ematique et Physique, Universit\'e catholique de Louvain, chemin du cyclotron 2 bte L7.01.02, B--1348 Louvain-la-Neuve, Belgium}

\thanks{The second author is a Research Director of the Fonds de la Recherche Scientifique--FNRS\@.}

\date{\today}

\dedicatory{Dedicated to Ji\v{r}\'{\i} Rosick\'y on the occasion of his eightieth birthday}



\begin{abstract}
	Gray proved that internal groups in a cartesian closed category form a locally algebraically cartesian closed (LACC) category; his proof shows that an internal group which is exponentiable in the base category is algebraically exponentiable. We show that it suffices that the internal group, pointed by its unit, is half-smash exponentiable: ``taking the half-smash product with it'' has a right adjoint. Unlike exponentiability, this condition is meaningful in pointed categories, such as the category of connected cocommutative coalgebras over a field, whose category of internal groups is, in characteristic zero, equivalent to the category of Lie algebras.
	Building on this, we prove an object-wise Kaluzhnin--Krasner embedding theorem: any extension of internal groups whose cokernel is half-smash exponentiable, and which admits a section in the base category, embeds into the corresponding wreath product, via the classical formula. In particular, this holds for all such extensions of internal groups in a cartesian closed category. This settles the case of extensions of crossed modules whose cokernel admits a section which is a functor, and recovers the Kaluzhnin--Krasner theorems for cocommutative Hopf algebras and for Lie algebras over a field of characteristic zero. Our proofs are categorically elementary: besides finite limits and the group axioms, they only use the universal property of the half-smash hom out of a fixed object.
\end{abstract}
\maketitle

\section*{Introduction}

\subsection*{The context}
The Kaluzhnin--Krasner Universal Embedding Theorem~\cite{KKThm}, proved by Marc Krasner and Lev Kaluzhnin in 1951, states that every extension of groups \({A\rker G\rcoker B}\), that is, any short exact sequence, in which \(A\) is the kernel of the second morphism and~\(B\) is the cokernel of the first, embeds into the wreath product of \(A\) and \(B\): there is an injective group morphism \(\phi_G\colon G\rtail A\wr B\). The theorem not only states that such a morphism exists, but also provides a construction of it. The wreath product \(A\wr B\) is the semidirect product \(A^B\rtimes B\), where \(A^B\) is the group of all functions \(B\to A\), with the pointwise multiplication, on which \(B\) acts by right translation:
\[
	A^B\times B\to A^B\colon (h,b)\mapsto {}^{b}h,\qquad\text{where }({}^{b}h)(x)=h(xb)\text{.}
\]
Given a section \(s\colon B\to G\) of the cokernel \(p\colon G\to B\) in \(\Set\), the morphism \(\phi_G\) sends an element \(g\) of \(G\) to \((h_g,p(g))\), where \(h_g(b)=s(b)\,g\,s(b\,p(g))^{-1}\in A\). As recalled in~\cite{BXTkrasner}, the wreath product is the middle object of a split extension
\[
	\begin{tikzcd}
		A^B\arrow[r,{Triangle[open,reversed]}->]&A\wr B\arrow[r,shift left,-{Triangle[open]}]&B\arrow[l,shift left, tail],
	\end{tikzcd}
\]
which allows us to view the Kaluzhnin--Krasner theorem as an embedding of extensions: for every extension \(A\rker G\rcoker B\), there is a monomorphism of group extensions
\begin{equation}\label{equation:MonoExG}
	\begin{tikzcd}
		A\arrow[r,{Triangle[open,reversed]}->,"j"]\arrow[d,"\phi_A"']&G\arrow[r,-{Triangle[open]},"p"]\arrow[d,"\phi_G"]&B\arrow[d,equal]\\
		A^B\arrow[r,{Triangle[open,reversed]}->]&A\wr B\arrow[r,shift left,-{Triangle[open]}]&B\arrow[l,shift left, tail].
	\end{tikzcd}
\end{equation}
Here, \(\phi_A\) is induced by the universal property of the kernel \(A^B\rker A\wr B\). This monomorphism is not canonical: it depends on the choice of the section~\(s\).

For split extensions, these embeddings come from an adjunction. Let us write \(\SpEx_B(\Gp)\) for the category of split extensions of groups over~\(B\). The kernel functor \(K_B\) has a right adjoint~\(R_B\):
\begin{align*}
	K_B & \colon \SpEx_B(\Gp)\to \Gp\colon \bigl(A\rker G\Splitepi B\bigr)\mapsto A,        \\
	R_B & \colon \Gp\to \SpEx_B(\Gp)\colon A\mapsto \bigl(A^B\rker A\wr B\Splitepi B\bigr).
\end{align*}
The unit of the adjunction \(K_B\dashv R_B\) at a split extension is its Kaluzhnin--Krasner embedding, with the splitting as the section~\(s\). Furthermore, \(K_B\) has a left adjoint~\(F_B\), which sends a group \(X\) to the split extension \(B\flat X\rker B+X\Splitepi B\), where \(B+X\) is the free product and
\[
	B\flat X\coloneq\Ker\bigl(\langle 1_B,0\rangle\colon B+X\to B\bigr)
\]
is the normal subgroup of \(B+X\) generated by~\(X\). Hence the functor \((-)^B\coloneq K_BR_B\colon \Gp\to \Gp\), which sends a group \(A\) to the group~\(A^B\), is right adjoint to the functor \(B\flat(-)\coloneq K_BF_B\colon \Gp\to \Gp\).

This latter interpretation of the embedding makes sense in general. In a pointed category \(\X\), an object \(B\) is called \emph{algebraically exponentiable}~\cite[Section~8.5]{GM-VdL3} when the kernel functor \(K_B\colon \SpEx_B(\X)\to\X\) has a right adjoint~\(R_B\); the middle object of the split extension \(R_B(A)\) is then the \emph{wreath product} \(A\wr B\) in~\(\X\). The category \(\X\) is \emph{locally algebraically cartesian closed}, or \emph{\LACC}, when every change-of-base functor between its categories of points has a right adjoint~\cite{GrayPhD, Gray1}. When \(\X\) is protomodular, this is the case precisely when every object of \(\X\) is algebraically exponentiable~\cite[Theorem~5.1]{Gray1}. So the category of groups is \LACC. More generally, Gray proved that the category \(\Gp(\X)\) of internal groups in a cartesian closed category \(\X\) with pullbacks is \LACC~\cite[Proposition~5.3]{Gray1}: in particular, for every internal group \(B\) in \(\X\), the kernel functor \(K_B\colon \SpEx_B(\Gp(\X))\to\Gp(\X)\) has a right adjoint~\(R_B\). Here, the kernel of the split extension \(R_B(A)\) is the exponential \(A^B\) in~\(\X\), with the pointwise group structure and the action of \(B\) by right translation, exactly as for groups. When \(\Gp(\X)\) is semi-abelian~\cite{Janelidze-Marki-Tholen}, the existence of \(R_B\) is equivalent to the functor \(B\flat(-)\colon \Gp(\X)\to \Gp(\X)\), defined as above with \(B+X\) the coproduct in \(\Gp(\X)\), having a right adjoint, which is then \((-)^B\) (Remark~\ref{rem:flat}).

\subsection*{This article}
This article has two aims. The first one is motivated by the close connection, uncovered in~\cite{BXTkrasner}, between the condition \LACC{} and the Kaluzhnin--Krasner Universal Embedding Theorem, which is available for groups~\cite{KKThm}, Lie algebras~\cite{PRS} and cocommutative Hopf algebras~\cite{BST,Bartholdi2026}: we want a categorical proof of this theorem, obtained by extending Gray's original proof that categories of internal groups in a cartesian closed category are \LACC{}.

The second aim is to generalise Gray's technique beyond a cartesian closed base category, to a context which includes the example of Lie algebras over a field of characteristic zero: this leads to the \emph{half-smash closed} categories alluded to in the title. The case of Lie algebras (including the internal variations of~\cite{GM-G}) has thus far stayed somewhat of an outlier, in the sense that essentially all other examples of \LACC{} semi-abelian categories we know of happen to be categories of internal groups in a cartesian closed category. Over a field of positive characteristic, or over a commutative ring~\cite{GrayLie}, we do not know whether Lie algebras are the internal groups in a half-smash closed category.

In fact, our proofs do not need the exponentials \((-)^B\) in the underlying category. In a pointed category \(\X\) with finite products, the \emph{half-smash product} \(B\hsmash X\) of two objects is the cokernel of the morphism \((0,1_B)\colon B\to X\times B\).\footnote{The symbol \(\hsmash\), which is the Cyrillic letter \emph{be}, for the half-smash product as in \(B\hsmash X\) is supposed to echo the ``b\'emol'' or ``flat'' symbol \(\flat\) as in \(B\flat X\), whose definition was recalled above, and which is commonly used in the theory of internal actions; as explained in Example~\ref{ex:halfsmash}~(3), the two constructions are at the same time closely related and formally dual to each other.} For instance, in the category of pointed sets, \(B\hsmash X\) is \(X\times B\) with the subset \(\{*\}\times B\) collapsed to a point. It suffices that the functor \(B\hsmash(-)\) has a right adjoint \([B,-]\), the \emph{half-smash hom} (Definition~\ref{def:halfsmashclosed} and Lemma~\ref{lemma:halfsmashadjunction}); for pointed sets, \([B,Z]\) is the set of all functions \(B\to Z\), which need not preserve the base point (Example~\ref{ex:halfsmash}). The reason is that each morphism with domain a product \(Y\times B\) which Gray's construction or the classical Kaluzhnin--Krasner embedding needs to curry (such as, for instance, \((a,b)\mapsto f({}^{b}a)\) or \((g,b)\mapsto s(b)\,g\,s(b\,p(g))^{-1}\)) sends \((e,b)\) to~\(e\). Such morphisms factor through \(B\hsmash Y\), so that they correspond to morphisms \(Y\to [B,Z]\). The wreath product can then be constructed exactly as for groups: \(A\wr B\) is the semidirect product \([B,A]\rtimes B\), for the pointwise group structure on \([B,A]\) and the action of \(B\) by right translation.

Unlike cartesian closedness, this condition is meaningful in pointed categories, where the zero object is the only exponentiable object: if \(B\) is exponentiable, then \(\Hom(B,A)\cong\Hom(0\times B,A)\cong\Hom(0,A^B)\) is a singleton for every object~\(A\). Conversely, half-smash products need a zero object, while a cartesian closed category is pointed only when it is trivial. This issue is, however, easily resolved, in the following entirely canonical way. A~category \(\X\) which is not pointed is replaced by its category \(T/\X\) of pointed objects. If \(B\) is an exponentiable object of \(\X\), then \((B,b)\) is half-smash exponentiable in \(T/\X\) for every point \(b\colon T\to B\), with the exponentials \(X^B\) as half-smash homs (Lemma~\ref{lemma:CCPointedeSmash}), while the internal groups in \(T/\X\) are the same as those in \(\X\) (Lemma~\ref{lemma:internalGroupsCoincide}). Our main results are the following.

\begin{theorem*}
	Let \(\X\) be a finitely complete category, and let \(B\) be an internal group in~\(\X\). Suppose that \(B\) is exponentiable in \(\X\) or, more generally, that the pointed object \((B,e_B)\) is half-smash exponentiable in \(T/\X\). Then \(B\) is algebraically exponentiable in \(\Gp(\X)\).
\end{theorem*}

\begin{theorem*}
	Let \(\X\) and \(B\) be as in the previous theorem, and let \(A\rker G\overset{p}{\rcoker} B\) be an extension in \(\Gp(\X)\) such that \(p\) admits a section \(s\colon B\to G\) in~\(\X\). Then there is a monomorphism of extensions, as in~\eqref{equation:MonoExG}, from \(A\rker G\rcoker B\) to the split extension
	\[
		R_B(A)=\bigl([B,A]\rker A\wr B\Splitepi B\bigr)\text{,}
	\]
	where \([B,A]\) is the half-smash hom from \((B,e_B)\) to \((A,e_A)\) in~\(T/\X\) (obtained as the exponential \(A^B\) when \(B\) is exponentiable in~\(\X\)) and \(A\wr B=[B,A]\rtimes B\). When \(s\) preserves the unit, which can always be arranged, this monomorphism is given in terms of elements by the same formula as for groups. Moreover, it is a split monomorphism in~\(\X\). In particular, \(G\) embeds into the wreath product \(A\wr B\).
\end{theorem*}

When \(\X\) is pointed, \(T/\X\) is isomorphic to \(\X\), and the condition says that \(B\) is half-smash exponentiable in~\(\X\). The first theorem is Corollary~\ref{cor:sufficientConditions}, which extends Gray's theorem; the second one is Theorem~\ref{theo:KKforhalf} together with Corollary~\ref{corol:KKalgemeenst} and Remark~\ref{rem:splitmono}. When \(s\) is a morphism of internal groups, the monomorphism of the second theorem is the unit of the adjunction \(K_B\dashv R_B\) at the split extension, as for groups (Remark~\ref{rem:unit}). When all objects satisfy the condition, we obtain the following (Corollaries~\ref{cor:sufficientConditionLACC} and~\ref{KaluzhninCC}).

\begin{corollary*}
	Let \(\X\) be a finitely complete category such that \(T/\X\) is half-smash closed; for instance, \(\X\) may be cartesian closed, or pointed and half-smash closed. Then the category \(\Gp(\X)\) is \LACC, and every extension \(A\rker G\overset{p}{\rcoker} B\) in \(\Gp(\X)\) such that \(p\) admits a section in \(\X\) embeds into the split extension \(R_B(A)\).
\end{corollary*}

When \(\X\) is cartesian closed, the first part of this corollary is Gray's theorem. These results apply to several categories of interest to us; see Section~\ref{sec:final}. Precrossed modules and crossed modules are the internal groups in the cartesian closed categories of reflexive graphs and of small categories, respectively. So we obtain a Kaluzhnin--Krasner embedding for every extension of crossed modules whose cokernel admits a section which is a functor, a case which was left open in~\cite{KKPCM}; such a section need not exist (Remark~\ref{rem:crude}). For an extension of topological groups, it suffices that the space \(B\) is core-compact and that \(p\) admits a continuous section, and then \(\phi_G\) is an embedding of topological spaces; see also~\cite{TopGrp}. Cocommutative Hopf algebras over a field are the internal groups in the cartesian closed category of cocommutative coalgebras, and we recover the embedding part of the Kaluzhnin--Krasner theorem of~\cite{BST, Bartholdi2026} for coalgebra-split extensions, those whose cokernel admits a section which is a morphism of coalgebras. The category of Lie algebras over a field of characteristic zero is equivalent to the category of internal groups in the category of connected cocommutative coalgebras. The latter category is pointed, so it is not cartesian closed, but it is half-smash closed. Together with results of Bartholdi~\cite[Corollary~6.2 and Theorem~D]{Bartholdi2026}, our results thus give back the Kaluzhnin--Krasner theorem for Lie algebras over such a field~\cite[Theorem~3.1]{PRS}, \cite[Theorem~6.3]{Bartholdi2026}.

Finally, this article may be read as an extended answer to a question asked by Walter Tholen at the end of the second author's talk~\cite{TVdL-Brno-Talk} during the International Category Theory Conference CT2025 held in Brno: \emph{What about local algebraic cartesian closedness and the Kaluzhnin--Krasner theorem in the semi-abelian dual of the category of pointed sets?} On the one hand, while being algebraically coherent~\cite{acc}, the category \(\Set_*^{\op}\) is not \LACC. Indeed, the points over an object \(B\) in \(\Set_*^{\op}\) are the split monomorphisms \(B\to A\) in \(\Set_*\) with a chosen retraction, and products of these are pullbacks over~\(B\). If \(B\) were algebraically exponentiable in \(\Set_*^{\op}\), then the functor which sends such a split monomorphism to its cokernel \(A/B\) in \(\Set_*\) would have a left adjoint, so it would preserve binary products, which is false as soon as \(B\) has at least two elements. On the other hand, by Lemma~\ref{lemma:CCPointedeSmash}, the category \(T/\mathcal{E}\) of pointed objects in any topos \(\mathcal{E}\) is half-smash closed, next to having a semi-abelian dual~\cite{Bourn:Dual-topos}. By Example~\ref{ex:halfsmash}~(3), this means that, for every object \(B\) of \((T/\mathcal{E})^{\op}\), the functor \(B\flat(-)\) has a left adjoint, while \(B\) would be algebraically exponentiable if \(B\flat(-)\) had a right adjoint (Remark~\ref{rem:flat}). So what holds in \(\Set_*^{\op}\) is not \LACC, but the existence of these left adjoints, which is half-smash closedness of~\(\Set_*\). By our results, the latter yields the condition \LACC\ and the Kaluzhnin--Krasner theorem for the internal groups in~\(\Set_*\), which are just the groups.

\subsection*{Structure of the paper}
Section~\ref{sec:definitions} introduces half-smash products and half-smash homs, internal groups and their actions, (split) extensions, algebraic exponentiability and \LACC. Remark~\ref{rem:flat} explains why, in a semi-abelian category, an object \(B\) is algebraically exponentiable precisely when the half-cosmash product \(B\flat(-)\) has a right adjoint. Section~\ref{sec:preparation} describes the extensions of internal groups which admit a section in the base category (Lemma~\ref{lemma:CAction}), and the internal groups and half-smash homs in a category of pointed objects. In Section~\ref{sec:LACC}, we construct the right adjoint \(R_B\) of the kernel functor for a half-smash exponentiable internal group \(B\) (Lemma~\ref{theo:Elementwise}), which proves the first theorem above. Section~\ref{sec:crude} recalls the crude embedding of~\cite{BXTkrasner}, which exists in every semi-abelian \LACC\ category, and explains what more is needed for a Kaluzhnin--Krasner embedding. Section~\ref{sec:KK} proves the Kaluzhnin--Krasner embedding theorem; one step of its proof is given in general in Appendix~\ref{app:step3}. Section~\ref{sec:final} treats the examples above and ends with two questions.

Throughout the article, we give self-contained, categorically elementary proofs. Many of them are written in terms of generalised elements, as explained in Section~\ref{sec:definitions}, so that they read like the classical proofs for groups.

\section{Definitions}\label{sec:definitions}

\begin{remark}
	We will write \(\rker\) for a normal monomorphism, \(\rcoker\) for a normal epimorphism, \(\rtail\) for a monomorphism, and \(\twoheadrightarrow\) for an epimorphism.
\end{remark}

\begin{definition}\label{def:eponentialObject}
	Let \(\X\) be a category with finite products and let \(Z\) and \(B\in \X\) be two objects. An object \(Z^B\) together with a morphism \({\eval\colon Z^B\times B\to Z}\) is an \defn{exponential object} if for any object \(X\) and morphism \(g\colon X\times B \to Z\) there is a unique morphism \(\tilde{g}\colon X\to Z^B\) such that the following diagram commutes:
	\[
		\begin{tikzcd}
			X\times B\arrow[d,dashed,"\tilde{g}\times 1_B"']\arrow[dr,"g"] & \\
			Z^B\times B\arrow[r,"\eval"'] & Z
		\end{tikzcd}
	\]
	This means we have a bijection \(\Hom_\X(X\times B, Z)\to \Hom_{\X}(X,Z^B)\), natural in~\(X\). Moreover, if the exponential object \(Z^B\) exists for every \(Z\), then these bijections define an adjunction between the functors
	\begin{align*}
		(\cdot) \times B\colon \X  \to \X\colon X\mapsto X\times B \qquad\text{and}\qquad
		(\cdot)^B\colon \X \to \X\colon X\mapsto X^B,
	\end{align*}
	so that \((\cdot) \times B\dashv (\cdot)^B\).
\end{definition}

\begin{definition}\label{def:halfsmashproduct}
	Let \(\X\) be a pointed category with finite products, and let \(B\) and \(X\) be objects of \(\X\). The \defn{half-smash product} \(B\hsmash X\) of \(B\) and \(X\) is the cokernel \(q_X\colon X\times B\to B\hsmash X\) of the morphism \((0,1_B)\colon B\to X\times B\), whenever this cokernel exists. In other words, giving a morphism \(h\colon B\hsmash X\to Z\) is the same thing as giving a morphism \({g\colon X\times B\to Z}\) such that \(g\circ (0,1_B)=0\), via \(g=h\circ q_X\):
	\[
		\begin{tikzcd}
			B\arrow[r,"{(0,1_B)}",tail] & X\times B\arrow[r,-{Triangle[open]},"q_X"]\arrow[dr,"g"'] & B\hsmash X\arrow[d,dashed,"h"]\\
			&& Z\text{.}
		\end{tikzcd}
	\]
	We write \(B\) on the left, although it is the second factor of \(X\times B\), because it is the object which stays fixed in what follows: the functor \(B\hsmash(-)\) is left adjoint to \([B,-]\) (Lemma~\ref{lemma:halfsmashadjunction}), as the half-cosmash product \(B\flat(-)\) of Example~\ref{ex:halfsmash}~(3) is in the opposite category.
\end{definition}

\begin{definition}\label{def:halfsmashclosed}
	Let \(\X\) be a pointed category with finite products, and let \(B\) and \(Z\) be objects of \(\X\). A \defn{half-smash hom} from \(B\) to \(Z\) is an object \([B,Z]\) together with a morphism \(\eval\colon [B,Z]\times B\to Z\) such that, for any object \(X\) and any morphism \(g\colon X\times B \to Z\) satisfying \(g\circ(0,1_B)=0\), there is a unique morphism \(\tilde{g}\colon X\to [B,Z]\) such that Diagram~\eqref{eq:halfsmash} commutes.
	\begin{equation}\label{eq:halfsmash}
		\begin{tikzcd}
			B\arrow[r,"{(0,1_B)}",tail] & X\times B\arrow[d,dashed,"\tilde{g}\times 1_B"']\arrow[dr,"g"] & \\
			& {[B,Z]}\times B\arrow[r,"\eval"'] & Z
		\end{tikzcd}
	\end{equation}
	We call the object \(B\) \defn{half-smash exponentiable} if a half-smash hom \([B,Z]\) exists for every object \(Z\) of \(\X\).
\end{definition}

Definition~\ref{def:halfsmashclosed} provides a morphism \(\tilde{g}\colon X\to [B,Z]\) for any given morphism \({g\colon X\times B\to Z}\) such that \(g\circ(0,1_B)=0\). It does not say that, conversely, every morphism \(X\to [B,Z]\) arises in this way, that is, that \(\eval\circ(h\times 1_B)\circ(0,1_B)=0\) for every \(h\colon X\to [B,Z]\). This is the content of the first part of the following lemma.

\begin{lemma}\label{lemma:halfsmashadjunction}
	Let \(\X\) be a pointed category with finite products, and let \(B\) be an object of \(\X\).
	\begin{enumerate}
		\item If \([B,Z]\) is a half-smash hom from \(B\) to \(Z\), then
		      \[
			      \eval\circ (0,1_B)=0\colon B\to Z\text{.}
		      \]
		      We deduce that \(\tilde{g}\mapsto \eval\circ(\tilde{g}\times 1_B)\) is a bijection, natural in \(X\), between the morphisms \(X\to [B,Z]\) and those \(g\colon X\times B\to Z\) satisfying \(g\circ(0,1_B)=0\).
		\item Suppose that the half-smash product \(B\hsmash X\) exists for every object \(X\) of \(\X\). Then \(B\) is half-smash exponentiable if and only if the functor
		      \[
			      B\hsmash(-)\colon \X\to\X
		      \]
		      has a right adjoint, and this right adjoint is then \([B,-]\colon \X\to\X\).
	\end{enumerate}
\end{lemma}
\begin{proof}
	(1) Take \(X=0\) and let \(g\) be the zero morphism \(0\times B\to Z\), which satisfies \(g\circ (0,1_B)=0\). The induced \(\tilde{g}\) is the unique morphism \(0\to [B,Z]\), and composing \(\tilde{g}\times 1_B\) with the isomorphism \((0,1_B)\colon B\to 0\times B\) gives \((0,1_B)\colon B\to [B,Z]\times B\). Hence \(\eval\circ(0,1_B)=g\circ (0,1_B)=0\). It follows that, for any \(\tilde{g}\colon X\to [B,Z]\), we have \(\eval\circ(\tilde{g}\times 1_B)\circ(0,1_B)=\eval\circ(0,1_B)=0\), so that the assignment is well defined. It is a bijection by definition of a half-smash hom, and it is natural in \(X\) because \(\eval\circ\bigl((\tilde{g}\circ f)\times 1_B\bigr)=\eval\circ(\tilde{g}\times 1_B)\circ(f\times 1_B)\) for any \(f\colon X'\to X\).

	(2) For any \(f\colon X'\to X\) we have \((f\times 1_B)\circ(0,1_B)=(0,1_B)\), so that \(f\times 1_B\) induces a morphism \(1_B\hsmash f\colon B\hsmash X'\to B\hsmash X\); this makes \(B\hsmash(-)\) into a functor. By the universal property of the cokernel, the morphisms \(h\colon B\hsmash X\to Z\) correspond, naturally in \(X\) and in \(Z\), to the morphisms \(g=h\circ q_X\colon X\times B\to Z\) such that \(g\circ(0,1_B)=0\). When \([B,Z]\) is a half-smash hom, these correspond in turn, by (1), to the morphisms \(\tilde{g}\colon X\to [B,Z]\). The following commutative diagram summarises the two correspondences:
	\[
		\begin{tikzcd}
			B\arrow[r,"{(0,1_B)}",tail] & X\times B\arrow[r,-{Triangle[open]},"q_X"]\arrow[d,dashed,"\tilde{g}\times 1_B"']\arrow[dr,"g"] & B\hsmash X\arrow[d,dashed,"h"]\\
			& {[B,Z]}\times B\arrow[r,"\eval"'] & Z
		\end{tikzcd}
	\]
	A half-smash hom \([B,Z]\) is thus the same thing as a representing object for the functor \(\Hom_{\X}\bigl(B\hsmash(-),Z\bigr)\colon \X^{\op}\to \Set\), via the bijection
	\[
		\Hom_{\X}(B\hsmash X,Z)\to \Hom_{\X}(X,[B,Z])\colon h\mapsto \tilde{g}\text{, where }g=h\circ q_X\text{,}
	\]
	natural in \(X\). The functor \(B\hsmash(-)\) has a right adjoint if and only if such a representing object exists for every \(Z\).
\end{proof}

\begin{example}\label{ex:halfsmash}
	\begin{enumerate}
		\item In the category \(\Set_*\) of pointed sets, \(B\hsmash X\) is the quotient of \(X\times B\) obtained by collapsing the subset \(\{*_X\}\times B\) to a point. The half-smash hom \([B,Z]\) is the set of all functions \(B\to Z\), pointed by the constant function onto the base point of \(Z\) (i.e., \(*_{[B,Z]}\colon y\mapsto *_Z\) for all \(y\in B\)), together with the usual evaluation. Note that the functions in \([B,Z]\) need not preserve the base point. Lemma~\ref{lemma:CCPointedeSmash} extends this example to the pointed objects of any category in which the relevant exponentials exist.
		\item Let \(\X\) be a pointed category with finite products in which, for all objects \(X\) and \(B\), the morphisms \((1_X,0)\colon X\to X\times B\) and \((0,1_B)\colon B\to X\times B\) are jointly epimorphic. Such a category is called a \defn{weakly unital category} in~\cite[Section~7.5]{MF-PhD}. Any unital category~\cite{malhomsem}, such as the category of groups or any semi-abelian category, is an example. If \(g\colon X\times B\to Z\) satisfies \(g\circ(0,1_B)=0\), then \(g\) and \(g\circ(1_X,0)\circ \pi_X\) agree on \((1_X,0)\) and on \((0,1_B)\), hence are equal. So the projection \(\pi_X\colon X\times B\to X\) is the cokernel of \((0,1_B)\), and \(B\hsmash X=X\). Likewise \([B,Z]=Z\), with as evaluation the projection \(\pi_Z\colon Z\times B\to Z\). Thus every object of \(\X\) is half-smash exponentiable, in a trivial way.
		\item Let \(\C\) be a semi-abelian category~\cite{Janelidze-Marki-Tholen}. Its opposite category \(\C^{\op}\) is pointed, its binary products are the coproducts of \(\C\), and its cokernels are the kernels of \(\C\). The morphism \((0,1_B)\colon B\to X\times B\) of \(\C^{\op}\) is the morphism \(\langle 0,1_B\rangle\colon X+B\to B\) of \(\C\), so the half-smash product \(B\hsmash X\) in \(\C^{\op}\) is the kernel of \(\langle 0,1_B\rangle\) in \(\C\). Up to the symmetry\footnote{The symmetry isomorphism is needed because in the literature, the order of the terms in the coproduct defining \(B\flat X\) is reversed, in comparison with the order of the factors in the product of Definition~\ref{def:halfsmashproduct}, which agrees with how cartesian closedness is commonly defined.} \(X+B\cong B+X\), this is the object
		      \[
			      B\flat X\coloneq\Ker\bigl(\langle 1_B,0\rangle\colon B+X\to B\bigr)
		      \]
		      of~\cite{BJK}, which underlies the monad \(B\flat(-)\) on \(\C\) whose algebras are the internal \(B\)-actions; see Remark~\ref{rem:flat}. From this perspective, \(B\flat X\) is a \defn{half-cosmash product}. Indeed, the \defn{cosmash product} \(X\cosmash Y\) of two objects \(X\) and \(Y\) of \(\C\) is the smash product---the joint cokernel of \((1_X,0)\colon X\to X\times Y\) and \((0,1_Y)\colon Y\to X\times Y\)---computed in \(\C^{\op}\), as in~\cite{Smash}: the kernel of the comparison morphism \(\langle (1_X,0),(0,1_Y)\rangle\colon X+Y\to X\times Y\). It is the intersection
		      \[
			      X\cosmash Y=X\flat Y\cap Y\flat X
		      \]
		      of two half-cosmash products, viewed as subobjects of \(X+Y\)~\cite[Section~5.2]{MM-NC}. In particular, \(B\cosmash X\) is a subobject of \(B\flat X\), and an internal \(B\)-action on \(X\) is determined by its restriction to \(B\cosmash X\), its \defn{core}~\cite{Actions}. Note that \(B\) is half-smash exponentiable in \(\C^{\op}\) (i.e., the functor \(B\hsmash(-)\colon\C^{\op}\to\C^{\op}\) has a \emph{right} adjoint) when the functor \(B\flat(-)\colon\C\to\C\) has a \emph{left} adjoint, whereas \(B\) is algebraically exponentiable in \(\C\) when \(B\flat(-)\) has a right adjoint (Remark~\ref{rem:flat}).
	\end{enumerate}
\end{example}

\begin{definition}
	A category \(\X\) is \defn{cartesian closed} if it satisfies the following:
	\begin{enumerate}
		\item It has a terminal object \(T\in \X\).
		\item It has finite products.
		\item For any objects \(A\) and \(B\) in \(\X\) there is an exponential object \(A^B\) in~\(\X\).
	\end{enumerate}
\end{definition}

\begin{definition}
	A finitely complete pointed category \(\X\) is \defn{half-smash closed} if every object of \(\X\) is half-smash exponentiable---that is, if for any two objects \(A\) and \(B\) of \(\X\) the half-smash hom \([B,A]\) exists.
\end{definition}

Throughout, \(T\) denotes the terminal object of a category \(\X\), whenever it exists, and \(\bang_Y\colon Y\to T\) denotes the unique morphism from an object \(Y\) to \(T\). We write \(1_Y\) for the identity morphism on \(Y\) and \(\diag_Y=(1_Y,1_Y)\colon Y\to Y\times Y\) for the diagonal.

We often add a description \emph{in terms of elements} to a morphism or an equation. Such a description is meant in the sense of generalised elements, so it makes sense in any category with finite products: an element of an object \(X\) is a morphism \(x\colon {U\to X}\) with arbitrary domain~\(U\), a morphism \(f\colon X\times X'\to Z\) sends elements \(x\) and \(x'\) to \(f(x,x')\coloneq f\circ(x,x')\), and for an element \(h\) of a half-smash hom \([B,Z]\) (or of an exponential \(Z^B\)) and an element \(b\) of \(B\) we write \(h(b)\coloneq\eval\circ(h,b)\). An equation between elements which holds for all elements is then equivalent to the corresponding equation between morphisms, as is seen by taking the product projections as elements.

\begin{definition}\label{def:internalgroup}
	Let \(\X\) be a category with finite products. An \defn{internal group} in \(\X\) is an object \(G\) of \(\X\) equipped with a \defn{multiplication}, a \defn{unit} and an \defn{inversion}
	\[
		m\colon G\times G\to G,\qquad
		e\colon T\to G,\qquad
		\inv\colon G\to G,
	\]
	which are morphisms of \(\X\) satisfying the internal versions of the group axioms (respectively associativity, the unit laws and the inverse laws):
	\begin{equation}\label{eq:internalgroup}
		\begin{aligned}
			m\circ (m\times 1_G)                                      & =m\circ (1_G\times m),                                          \\
			m\circ\bigl(1_G\times (e\circ \bang_G)\bigr)\circ \diag_G & =1_G=m\circ\bigl((e\circ \bang_G)\times 1_G\bigr)\circ \diag_G, \\
			m\circ (1_G \times \inv) \circ \diag_G                    & =e\circ \bang_G=m\circ (\inv \times 1_G) \circ \diag_G.
		\end{aligned}
	\end{equation}
	In the first equation we leave the canonical isomorphism \((G\times G)\times G\cong G\times (G\times G)\) implicit. When several internal groups are involved, we write \(m_G\), \(e_G\) and \(\inv_G\). A \defn{morphism of internal groups} from \(G\) to \(H\) is a morphism \(f\colon G\to H\) of \(\X\) such that \(f\circ m_G=m_H\circ (f\times f)\); such an \(f\) automatically preserves the unit and the inversion. Internal groups in \(\X\) and their morphisms form the category \(\Gp(\X)\) of internal groups in \(\X\).

	The terminal object \(T\) carries a unique internal group structure, which makes it a zero object in \(\Gp(\X)\); in this context we also write \(0\coloneq T\). The zero morphism from \(G\) to \(H\) is \(e_H\circ \bang_G\). More generally, for any object \(X\) of \(\X\) and any internal group \(H\), we write \(0_{X,H}\coloneq e_H\circ \bang_X\colon X\to H\), or simply \(0\) when confusion is unlikely.
\end{definition}

In terms of elements, the product of two elements \(x\), \(x'\colon U\to G\) of an internal group \(G\) is \(xx'=m_G\circ(x,x')\), which we also write as \(x\cdot x'\). Together with the unit \(e=0_{U,G}\) and the inverses \(x^{-1}=\inv_G\circ x\), this product makes \(\Hom_{\X}(U,G)\) into a group, by the axioms~\eqref{eq:internalgroup}. Moreover, \((x\cdot x')\circ u=(x\circ u)\cdot(x'\circ u)\) for any morphism \(u\colon U'\to U\), and \(f\circ(x\cdot x')=(f\circ x)\cdot(f\circ x')\) for any morphism of internal groups \(f\colon G\to H\). So computations with elements of internal groups which only use the group axioms, and the fact that morphisms of internal groups preserve products, are valid in any category with finite products.

\begin{definition}\label{def:actionOfInerGroups}
	Let \(\X\) be a category with finite products, and let \(B\) be an internal group in \(\X\). We write \(\pi_k\) for the \(k\)-th projection of a finite product. An \defn{action} of \(B\) on an internal group \(A\) is a morphism \(\alpha\colon A\times B\to A\) of \(\X\), to be thought of as sending a pair \((a,b)\) to the conjugate \({}^{b}a\), which satisfies the following conditions:
	\begin{enumerate}[label=(A\arabic*),ref=(A\arabic*)]
		\item\label{act:mult} \(\alpha\circ(m_A\times 1_B)=m_A\circ\bigl(\alpha\circ(\pi_1,\pi_3),\alpha\circ(\pi_2,\pi_3)\bigr)\colon{A\times A\times B\to A}\), which expresses that \({}^{b}(aa')={}^{b}a\,{}^{b}a'\);
		\item\label{act:assoc} \(\alpha\circ(\alpha\times 1_B)=\alpha\circ\bigl(\pi_1,m_B\circ(\pi_3,\pi_2)\bigr)\colon A\times B\times B\to A\), which expresses that \({}^{b}({}^{b'}a)={}^{bb'}a\);
		\item\label{act:unit} \(\alpha\circ(1_A,0_{A,B})=1_A\colon A\to A\), which expresses that \({}^{e}a=a\).
	\end{enumerate}
	A morphism of \(B\)-actions from \((A,\alpha)\) to \((A',\alpha')\) is a morphism of internal groups \(f\colon A\to A'\) which is \defn{equivariant}, meaning that \(f\circ \alpha=\alpha'\circ(f\times 1_B)\). We write \(\Act_B(\Gp(\X))\) for the category of \(B\)-actions.

	The \defn{semidirect product} \(A\rtimes B\) of a \(B\)-action \((A,\alpha)\) is the object \(A\times B\) of \(\X\), equipped with the multiplication
	\begin{equation}\label{eq:semidirect}
		m_{A\rtimes B}\coloneq\bigl(m_A\circ(\pi_1,\alpha\circ(\pi_3,\pi_2)),m_B\circ(\pi_2,\pi_4)\bigr)\colon (A\times B)\times (A\times B)\to A\times B,
	\end{equation}
	which expresses that \((a,b)(a',b')=(a\,{}^{b}a',bb')\), with the unit \((e_A,e_B)\) and with the inversion \(\bigl(\alpha\circ(\inv_A\circ\pi_1,\inv_B\circ\pi_2),\inv_B\circ\pi_2\bigr)\). Exactly as for ordinary groups, Conditions~\ref{act:mult}--\ref{act:unit} imply that \(A\rtimes B\) is an internal group, and that the morphisms \((1_A,0_{A,B})\colon A\to A\rtimes B\), \(\pi_2\colon A\rtimes B\to B\) and \((0_{B,A},1_B)\colon B\to A\rtimes B\) are morphisms of internal groups.
\end{definition}

\begin{definition}\label{definition:defsplit}
	Let \(\X\) be a pointed category.
	\begin{enumerate}
		\item An \defn{extension} is a short exact sequence of \(\X\)-objects:
		      \[
			      \begin{tikzcd}
				      0\arrow[r]&A\arrow[r,"j",{Triangle[open,reversed]}->]&G\arrow[r,-{Triangle[open]},"p"] &B\arrow[r]&0
			      \end{tikzcd}
		      \]
		      where \(j\) is a kernel of \(p\) and \(p\) is a cokernel of \(j\). We denote the category of extensions over \(B\) by \(\Ex_B(\X)\). A morphism \((\phi_A,\phi_G)\) in \(\Ex_B(\X)\) from an extension \(A\overset{j}{\rker} G\overset{p}{\rcoker} B\) to an extension \(A'\overset{j'}{\rker} G'\overset{p'}{\rcoker} B\) consists of morphisms \(\phi_A\colon A\to A'\) and \(\phi_G\colon G\to G'\) of \(\X\) such that \(j'\circ \phi_A=\phi_G\circ j\) and \(p'\circ \phi_G=p\).
		\item  A \defn{split extension} is an extension with a section \(s\colon B\rtail G\) in \(\X\) such that \(p \circ s=1_B\); we have:
		      \[
			      \begin{tikzcd}
				      0\arrow[r]&A\arrow[r,"j",{Triangle[open,reversed]}->]&G\arrow[r,-{Triangle[open]},"p",shift left] &B\arrow[r]\arrow[l,shift left, tail,"s"]&0.
			      \end{tikzcd}
		      \]
		      We denote the category of split extensions over \(B\) by \(\SpEx_B(\X)\). A morphism in \(\SpEx_B(\X)\) is a morphism of extensions \((\phi_A,\phi_G)\) such that, moreover, \(\phi_G \circ s=s'\).
		\item \cite{GM-VdL3,BXTkrasner} An object \(B\) of \(\X\) is \defn{algebraically exponentiable} if the functor
		      \[
			      K_B\colon \SpEx_B(\X)\to \X\colon (A\rker G \Splitepi B)\mapsto A
		      \]
		      has a right adjoint \(R_B\colon \X\to \SpEx_B(\X)\). The middle object of the split extension \(R_B(A)\) is then the \defn{wreath product} \(A\wr B\) of \(A\) and~\(B\).
		\item \cite{GrayPhD,Gray1} We call \(\X\) \defn{locally algebraically cartesian closed} or \defn{\LACC} if every object in \(\X\) is algebraically exponentiable.\footnote{Usually, a category is called \LACC\ when every change-of-base functor between its categories of points has a right adjoint. When \(\X\) is protomodular, the two conditions are equivalent~\cite[Theorem~5.1]{Gray1}.}
	\end{enumerate}
\end{definition}

\begin{remark}[Internal actions in semi-abelian categories]\label{rem:flat}
	Let \(\C\) be a semi-abelian category~\cite{Janelidze-Marki-Tholen}, and let \(B\) be an object of \(\C\). The kernel functor \(K_B\colon \SpEx_B(\C)\to \C\) has a left adjoint \(F_B\), which sends an object \(X\) to the split extension
	\[
		\begin{tikzcd}
			B\flat X\arrow[r,{Triangle[open,reversed]}->]&B+X\arrow[r,shift left,"{\langle 1_B,0\rangle}",-{Triangle[open]}]&B,\arrow[l,shift left,tail,"\iota_B"]
		\end{tikzcd}
	\]
	where \(\iota_B\) is the coproduct injection~\cite{Bourn-Janelidze:Semidirect, BJK}. The internal \(B\)-actions in \(\C\) are the algebras for the induced monad \(B\flat(-)=K_BF_B\) on \(\C\)~\cite{BJK}. The functor \(K_B\) is monadic~\cite{Bourn-Janelidze:Semidirect}, \cite[Section~4.2]{Janelidze-Marki-Tholen}, so that split extensions over \(B\) and internal \(B\)-actions are equivalent notions: a split extension induces an action on its kernel, and an action \(\xi\colon B\flat A\to A\) determines a split extension, whose middle object is the \defn{semidirect product} \(A\rtimes_\xi B\). For instance, in the category of groups, \(B\flat X\) is the normal subgroup of the free product \(B+X\) generated by \(X\), and a \(B\flat(-)\)-algebra structure on \(X\) is an action of \(B\) on \(X\) by automorphisms. For internal groups in a category with finite products, Lemma~\ref{lemma:CAction} describes split extensions in terms of actions as in Definition~\ref{def:actionOfInerGroups}, without using coproducts.

	In particular, \(B\) is an algebraically exponentiable object if and only if the functor \(B\flat(-)\colon\C\to\C\) has a right adjoint. Indeed, if \(K_B\dashv R_B\), then \(B\flat(-)=K_BF_B\dashv K_BR_B\). Conversely, since \(K_B\) is monadic, it has a right adjoint as soon as the monad \(B\flat(-)\) does~\cite[Proposition~3.3]{EilenbergMoore1965}: the algebras for a monad with a right adjoint are the coalgebras for the induced comonad, and their forgetful functor has the cofree coalgebra functor as a right adjoint. In the context of Lemma~\ref{theo:Elementwise}, when \(\C=\Gp(\X)\) is semi-abelian, this right adjoint sends an internal group \(A\) to the internal group \([B,A]\), the kernel of the wreath product split extension. So the half-smash hom functor \([B,-]\) is right adjoint to \(B\hsmash(-)\) on \(\X\), and its lift to internal groups is right adjoint to the half-cosmash product \(B\flat(-)\) on \(\Gp(\X)\).
\end{remark}

\section{Preparation}\label{sec:preparation}

The next result is a consequence of the standard fact that limits of internal groups are calculated in the underlying category.

\begin{lemma}\label{lemma:kernel}
	Let \(\X\) be a finitely complete category. Every morphism of internal groups \(p\colon G\to B\) has a kernel in \(\Gp(\X)\), and any such kernel \(j\colon A\to G\) is an equaliser of \(p\) and \(0_{G,B}\) in \(\X\). In particular, an element \(g\) of \(G\) is of the form \(j(a)\) for some element \(a\) of \(A\) if and only if \(p(g)=e\), and then \(a\) is unique.
\end{lemma}
\begin{proof}
	Let \(j\colon A\to G\) be an equaliser of \(p\) and \(0_{G,B}\) in \(\X\), so that the elements of \(A\) correspond, via \(j\), to the elements \(g\) of \(G\) such that \(p(g)=e\). Since \(p\) is a morphism of internal groups, these elements contain the unit and are closed under products and inverses. Hence \(m_G\circ(j\times j)\), \(e_G\) and \(\inv_G\circ j\) factor through \(j\), which equips \(A\) with a multiplication, a unit and an inversion; they satisfy the axioms~\eqref{eq:internalgroup} because those of \(G\) do and \(j\) is a monomorphism. By construction, \(j\) is a morphism of internal groups, and \(p\circ j=0\). If \(f\colon H\to G\) is a morphism of internal groups such that \(p\circ f=0\), then \(f=j\circ f'\) for a unique morphism \(f'\colon H\to A\) of \(\X\), and \(f'\) is a morphism of internal groups, because
	\[
		j\circ f'\circ m_H=f\circ m_H=m_G\circ(f\times f)=j\circ m_A\circ(f'\times f')\text{.}
	\]
	So \(j\) is a kernel of \(p\) in \(\Gp(\X)\). Since kernels are unique up to isomorphism, every kernel of \(p\) in \(\Gp(\X)\) is an equaliser of \(p\) and \(0_{G,B}\) in \(\X\).
\end{proof}

The following lemma describes the extensions of internal groups which admit a section in the base category.

\begin{lemma}\label{lemma:CAction}
	Let \(\X\) be a finitely complete category, let
	\[
		\begin{tikzcd}
			A\arrow[r,"j",{Triangle[open,reversed]}->]&G\arrow[r,"p",-{Triangle[open]}]&B
		\end{tikzcd}
	\]
	be an extension in \(\Gp(\X)\), and let \(s\colon B\to G\) be a morphism of \(\X\) such that \(p\circ s=1_B\), which need not be a morphism of internal groups.
	\begin{enumerate}
		\item There is a unique morphism \(q\colon G\to A\) of \(\X\) such that
		      \[
			      j\circ q=m_G\circ(1_G,\inv_G\circ s\circ p)\text{;}
		      \]
		      in terms of elements, \(q(g)=g\,s(p(g))^{-1}\). It satisfies \(q\circ s=0_{B,A}\), and also \(q\circ j=1_A\) when \(s\circ e_B=e_G\) (for instance, when \(\X\) is pointed), but it need not be a morphism of internal groups.
		\item The morphism \(\psi\coloneq(q,p)\colon G\to A\times B\) is an isomorphism in \(\X\), with inverse \(m_G\circ(j\times s)\). So \(G\) is a product of \(A\) and \(B\) in \(\X\), though not necessarily in \(\Gp(\X)\).
		\item There is a unique morphism \(\alpha\colon A\times B\to A\) of \(\X\) such that
		      \[
			      j\circ \alpha=m_G\circ\bigl(m_G\circ(s\circ\pi_2,j\circ \pi_1),\inv_G\circ s\circ \pi_2\bigr);
		      \]
		      in terms of elements, \(\alpha(a,b)=s(b)\,a\,s(b)^{-1}\).
	\end{enumerate}
	Suppose now that, moreover, \(s\) is a morphism of internal groups, so that we have a split extension \(A\rker G \Splitepi B\).
	\begin{enumerate}[resume]
		\item The morphism \(\alpha\) is an action of \(B\) on \(A\), called the \defn{conjugation action}, and \(\psi\colon G\to A\rtimes B\) is an isomorphism of internal groups such that \(\psi\circ j=(1_A,0)\), \(\pi_2\circ \psi=p\) and \(\psi\circ s=(0,1_B)\).
		\item If \((\phi_A,\phi_G)\) is a morphism of split extensions in \(\Gp(\X)\), as in the diagram
		      \begin{equation}\label{equation:morphismSplit}
			      \begin{tikzcd}
				      A \arrow[rr,"j",{Triangle[open,reversed]}->]\arrow[dd,"\phi_A"]&&G\arrow[dd,"\phi_G"]\arrow[rr,-{Triangle[open]},"p",shift left]
				      &&B\arrow[dd,equal]\arrow[ll,tail,shift left,"s"]\\
				      &&&&\\
				      A'\arrow[rr,"j'",{Triangle[open,reversed]}->]&&G'
				      \arrow[rr,-{Triangle[open]},"p'",shift left]
				      &&B\arrow[ll,tail,shift left,"s'"]
			      \end{tikzcd}
		      \end{equation}
		      then \(\phi_A\) is equivariant with respect to the conjugation actions \(\alpha\) and \(\alpha'\) of the two split extensions: \(\alpha'\circ (\phi_A\times 1_B)=\phi_A\circ\alpha\).
	\end{enumerate}
\end{lemma}
\begin{proof}
	As explained after Definition~\ref{def:internalgroup}, we may argue in terms of elements. By Lemma~\ref{lemma:kernel}, the monomorphism of internal groups \(j\) identifies the elements of \(A\) with the elements \(g\) of \(G\) such that \(p(g)=e\). We therefore regard \(A\) as a subgroup of \(G\), and write \(a\) for \(j(a)\). Recall that \(p\) preserves products, the unit and inverses, and that \(p(s(b))=b\) for every element \(b\) of \(B\).

	(1) For every element \(g\) of \(G\), we have \(p\bigl(g\,s(p(g))^{-1}\bigr)=p(g)\,p(g)^{-1}=e\). Hence, by Lemma~\ref{lemma:kernel}, the morphism \(m_G\circ(1_G,\inv_G\circ s\circ p)\), which sends \(g\) to \(g\,s(p(g))^{-1}\), factors uniquely through \(j\); this gives \(q\). For every element \(b\) of \(B\), we have \(q(s(b))=s(b)\,s(b)^{-1}=e\), so that \(q\circ s=0_{B,A}\). If \(s\circ e_B=e_G\), then \(q(a)=a\,s(e)^{-1}=a\) for every element \(a\) of \(A\), because \(p(a)=e\); so \(q\circ j=1_A\).

	(2) In terms of elements, \(\psi(g)=\bigl(g\,s(p(g))^{-1},p(g)\bigr)\), and \(m_G\circ(j\times s)\) sends \((a,b)\) to \(a\,s(b)\). Since \(p(a\,s(b))=e\,b=b\), we find
	\[
		\psi\bigl(a\,s(b)\bigr)=\bigl(a\,s(b)\,s(b)^{-1},b\bigr)=(a,b)\text{,}
	\]
	while \(m_G\circ(j\times s)\) sends \(\psi(g)\) to \(q(g)\,s(p(g))=g\,s(p(g))^{-1}\,s(p(g))=g\). So \(\psi\) and \(m_G\circ(j\times s)\) are inverse to each other.

	(3) For all elements \(a\) of \(A\) and \(b\) of \(B\), we have \(p\bigl(s(b)\,a\,s(b)^{-1}\bigr)=b\,e\,b^{-1}=e\). Hence the morphism \(m_G\circ\bigl(m_G\circ(s\circ\pi_2,j\circ \pi_1),\inv_G\circ s\circ \pi_2\bigr)\), which sends \((a,b)\) to \(s(b)\,a\,s(b)^{-1}\), factors uniquely through \(j\); this gives \(\alpha\).

	(4) Now \(s\) is a morphism of internal groups, so that \(s(bb')=s(b)\,s(b')\) and \(s(e)=e\). Writing \({}^{b}a\coloneq\alpha(a,b)=s(b)\,a\,s(b)^{-1}\), Conditions~\ref{act:mult}--\ref{act:unit} say that \({}^{b}(aa')={}^{b}a\,{}^{b}a'\), that \({}^{b}({}^{b'}a)={}^{bb'}a\) and that \({}^{e}a=a\). Exactly as for ordinary groups, the first holds because conjugation by \(s(b)\) preserves products, and the other two hold because \(s\) preserves products and the unit. By (1), we have \(\psi\circ j=(q\circ j,p\circ j)=(1_A,0)\) and \(\psi\circ s=(q\circ s,p\circ s)=(0,1_B)\), while \(\pi_2\circ \psi=p\) by definition. Since \(\psi\) is an isomorphism in \(\X\) by (2), it remains to prove that \(\psi\) is a morphism of internal groups \(G\to A\rtimes B\); then so is its inverse. By the definition~\eqref{eq:semidirect} of the multiplication of \(A\rtimes B\),
	\[
		\psi(g)\,\psi(g')=\bigl(q(g)\,{}^{p(g)}q(g'),p(g)\,p(g')\bigr)\text{,}
	\]
	where \(p(g)\,p(g')=p(gg')\) and
	\begin{align*}
		q(g)\,{}^{p(g)}q(g') & =g\,s(p(g))^{-1}\,s(p(g))\,g'\,s(p(g'))^{-1}\,s(p(g))^{-1} \\
		                     & =gg'\,s\bigl(p(g)\,p(g')\bigr)^{-1}=q(gg')\text{.}
	\end{align*}
	So \(\psi(g)\,\psi(g')=\psi(gg')\).

	(5) We also regard \(A'\) as a subgroup of \(G'\). Since \(\phi_G\) is a morphism of internal groups such that \(\phi_G\circ j=j'\circ \phi_A\) and \(\phi_G\circ s=s'\), we have, for all elements \(a\) of \(A\) and \(b\) of \(B\),
	\[
		\phi_A\bigl(\alpha(a,b)\bigr)=\phi_G\bigl(s(b)\,a\,s(b)^{-1}\bigr)=s'(b)\,\phi_A(a)\,s'(b)^{-1}=\alpha'\bigl(\phi_A(a),b\bigr)\text{.}\qedhere
	\]
\end{proof}

\begin{remark}
	Lemma~\ref{lemma:CAction} works for split extensions of internal groups, but not for split extensions elsewhere. For instance, a split extension of monoids \({A\rker G\Splitepi B}\) is called \emph{Schreier} when every element \(g\) of \(G\) can be written as \(g=a\,s(p(g))\) for a unique element \(a\) of \(A\)~\cite[Definition~2.6]{BM-FMS}, a notion inspired by~\cite{Patchkoria}; equivalently, the map \(A\times B\to G\colon (a,b)\mapsto a\,s(b)\) is a bijection. Schreier split extensions correspond to monoid actions, via the semidirect product construction~\cite[Theorem~2.9]{BM-FMS}. Not every split extension of monoids is Schreier, and in general \(G\) need not be isomorphic to \(A\times B\), neither as monoids nor as sets. For instance, let \(A=B=\{0,1\}\) be the two-element monoid under multiplication, and \(G=\{(a,b)\in A\times B\mid a\leq b\}\) the three-element submonoid of \(A\times B\). Then the morphisms \(a\mapsto (a,1)\), \((a,b)\mapsto b\) and \(b\mapsto (b,b)\) form a split extension of monoids \(A\rker G\Splitepi B\): the Artin glueing of the two-element frame with itself, which is a motivating example of the weakly Schreier extensions studied in~\cite{FaulWeak}. See also~\cite[Section~3.4]{DeBaecke-Monoids}.
\end{remark}

\begin{definition}\label{def:pointedobjects}
	Let \(\X\) be a category with a terminal object \(T\). The category \(T/\X\) of \defn{pointed objects} in \(\X\) has as objects the pairs \((X,x)\) where \(X\) is an object of \(\X\) and \(x\colon T\to X\) is a morphism, while a morphism \((X,x)\to(X',x')\) is a morphism \(\xi\colon X\to X'\) of \(\X\) such that the following diagram commutes:
	\[
		\begin{tikzcd}
			&T\arrow[dl,"x"']\arrow[dr,"x'"]&\\
			X\arrow[rr,"\xi"']&&X'.
		\end{tikzcd}
	\]
\end{definition}

The object \((T,1_T)\) is both initial and terminal, so that the category \(T/\X\) is pointed; the zero morphism \((Y,y)\to(X,x)\) is \(x\circ \bang_Y\). Limits in \(T/\X\) are computed as in \(\X\): in particular, when \(\X\) has binary products,
\[
	(G,g)\times(B,b)=\bigl(G\times B,(g,b)\bigr).
\]

\begin{lemma}\label{lemma:CCPointedeSmash}
	Let \(\X\) be a finitely complete category, and let \(B\) be an exponentiable object of \(\X\). Then for every morphism \(b\colon T\to B\), the object \((B,b)\) is half-smash exponentiable in \(T/\X\). More precisely, for every object \((X,x)\) of \(T/\X\), the half-smash hom is:
	\[
		[(B,b),(X,x)]=(X^B,f),
	\]
	where \(f\colon T\to X^B\) is the unique morphism such that \(\eval\circ(f\times 1_B)=x\circ \bang_{T\times B}\), and the evaluation is the evaluation morphism \(\eval\colon X^B\times B\to X\) of \(\X\). In particular, if \(\X\) is cartesian closed, then \(T/\X\) is half-smash closed.
\end{lemma}
\begin{proof}
	We prove that \((X^B,f)\), together with the morphism \(\eval\), is a half-smash hom from \((B,b)\) to \((X,x)\) in \(T/\X\). First of all, \(\eval\) is a morphism
	\[
		(X^B,f)\times (B,b)\to (X,x)
	\]
	of \(T/\X\), because
	\[
		\eval\circ (f,b)=\eval\circ (f\times 1_B)\circ (1_T,b)=x\circ \bang_{T\times B}\circ (1_T,b)=x.
	\]
	Now let \((G,g)\) be an object and \(\xi\colon (G,g)\times (B,b)\to (X,x)\) a morphism of \(T/\X\) such that \(\xi\circ (0,1_B)=0\), as in the diagram
	\begin{equation}\label{eq:extohalssmash}
		\begin{tikzcd}
			(B,b)\arrow[r,"{(0,1_B)}",tail] & (G,g)\times (B,b)\arrow[d,dashed,"\tilde{\xi}\times 1_B"']\arrow[dr,"\xi"] & \\
			& (X^B,f)\times (B,b)\arrow[r,"\eval"'] & (X,x)\text{.}
		\end{tikzcd}
	\end{equation}
	Since the zero morphism \((B,b)\to (G,g)\) is \(g\circ \bang_B\) and the zero \({(B,b)\to (X,x)}\) is \(x\circ \bang_B\), this condition means that
	\begin{equation}\label{eq:xiConstant}
		\xi\circ (g\circ \bang_B,1_B)=x\circ \bang_B
	\end{equation}
	in \(\X\); in terms of elements, \(\xi(g,y)=x\) for every element \(y\) of~\(B\).
	Since \(B\) is exponentiable in \(\X\), there is a unique morphism \(\tilde{\xi}\colon G\to X^B\) of \(\X\) such that \({\eval\circ (\tilde{\xi}\times 1_B)}=\xi\). In particular, at most one morphism of \(T/\X\) can make Diagram~\eqref{eq:extohalssmash} commute, so it suffices to prove that \(\tilde{\xi}\) is a morphism \((G,g)\to (X^B,f)\) of \(T/\X\), which means that \(\tilde{\xi}\circ g=f\). Writing \(\pi_B\colon T\times B\to B\) for the product projection, we have \(g\times 1_B=(g\circ \bang_B,1_B)\circ \pi_B\), so that
	\[
		\eval\circ \bigl((\tilde{\xi}\circ g)\times 1_B\bigr)=\xi\circ (g\times 1_B)=\xi\circ (g\circ \bang_B,1_B)\circ \pi_B=x\circ \bang_B\circ \pi_B=x\circ \bang_{T\times B}
	\]
	by~\eqref{eq:xiConstant}. By the uniqueness in the definition of \(f\), it follows that \(\tilde{\xi}\circ g=f\).
\end{proof}

\begin{lemma}\label{lemma:internalGroupsCoincide}
	Let \(\X\) be finitely complete. The forgetful functor \({T/\X\to \X}\) induces an isomorphism of categories \(\Gp(T/\X)\to \Gp(\X)\), whose inverse sends an internal group \(G\) in \(\X\) to the pointed object \((G,e_G)\), equipped with the same structure morphisms \(m_G\), \(e_G\) and \(\inv_G\).
\end{lemma}
\begin{proof}
	The unit of an internal group in \(T/\X\) with underlying object \((G,g)\) is a morphism \((T,1_T)\to (G,g)\) of \(T/\X\), so it is \(g\) itself. Conversely, if \(G\) is an internal group in \(\X\), then \(m_G\circ(e_G,e_G)=e_G\) and \(\inv_G\circ e_G=e_G\), so that \(m_G\), \(e_G\) and \(\inv_G\) are morphisms of \(T/\X\); and any morphism of internal groups \(f\colon G\to H\) in \(\X\) satisfies \(f\circ e_G=e_H\). Since finite limits in \(T/\X\) are computed as in \(\X\), the axioms~\eqref{eq:internalgroup} hold in \(T/\X\) if and only if they hold in \(\X\).
\end{proof}

From now on we identify \(\Gp(T/\X)\) with \(\Gp(\X)\) through this isomorphism.

\section{The condition \texorpdfstring{\LACC}{(LACC)} for half-smash closed categories}\label{sec:LACC}
The main result of this section, Corollary~\ref{cor:sufficientConditionLACC}, extends the following result of Gray.

\begin{theorem*}[{\cite[Proposition~5.3]{Gray1}}]
	Let \(\X\) be a cartesian closed category with pullbacks. The pullback functor along any morphism \(p\colon E\to B\) in the category \(\Gp(\X)\) of internal groups has a right adjoint.
\end{theorem*}

Since \(\Gp(\X)\) is protomodular~\cite[Example~3.1.16]{malhomsem}, by~\cite[Theorem~5.1]{Gray1} this is equivalent to \(\Gp(\X)\) being \LACC\ in the sense of Definition~\ref{definition:defsplit}, that is, to the following theorem.

\begin{theorem}\label{theo:LACCCC}
	Consider a finitely complete cartesian closed category \(\X\). For any internal group \(B\in\Gp(\X)\), the following functor has a right adjoint:
	\[
		K_B\colon\SpEx_B(\Gp(\X))\to\Gp(\X)\colon\bigl(A\rker G\Splitepi B\bigr)\mapsto A.
	\]
\end{theorem}

We deduce Theorem~\ref{theo:LACCCC} from the following more general lemma, combined with Lemma~\ref{lemma:CCPointedeSmash}; see Corollary~\ref{cor:sufficientConditions}.

\begin{lemma}\label{theo:Elementwise}
	Consider a finitely complete pointed category \(\X\). For any internal group \(B\in \Gp(\X)\) which is half-smash exponentiable in \(\X\) (as in Definition~\ref{def:halfsmashclosed}), the following functor has a right adjoint:
	\begin{align*}
		K_B\colon\SpEx_B(\Gp(\X))\to
		\Gp(\X)\colon
		\bigl(A\rker G\Splitepi B\bigr)\mapsto A.
	\end{align*}
	In other words, if \(B\in \Gp(\X)\) is half-smash exponentiable in \(\X\), then it is algebraically exponentiable in \(\Gp(\X)\). Moreover, there is an explicit construction:
	\[
		R_B\colon \Gp(\X)\to \SpEx_B(\Gp(\X))\colon X \mapsto\bigl([B,X]\rker [B,X]\rtimes B \Splitepi B\bigr).
	\]
\end{lemma}

The following proof is inspired by the proof due to James Gray in~\cite[Proposition~5.3]{Gray1}, which it encompasses by Lemma~\ref{lemma:CCPointedeSmash}. It is useful since it does not only provide existence, but also an explicit construction of the right adjoint.
\begin{proof}
	By~\cite[Theorem~IV.1.2]{MacLane}, to prove that \(K_B\) has a right adjoint, it suffices to prove that for any \(X\in \Gp(\X)\) the comma category \((K_B\downarrow X)\) has a terminal object.

	\emph{Step 1.} Consider the half-smash hom \([B,X]\) in \(\X\); it will be the kernel of the terminal split extension we are constructing. We first make \([B,X]\) into an internal group equipped with a \(B\)-action. Recall from Lemma~\ref{lemma:halfsmashadjunction} that a morphism \({g\colon U\times B\to X}\) is of the form \(\eval\circ(\tilde{g}\times 1_B)\) as soon as \(g\circ(0,1_B)=0\), and that two morphisms \(u\), \(v\colon U\to [B,X]\) are equal as soon as \({\eval\circ(u\times 1_B)=\eval\circ(v\times 1_B)}\). We define the multiplication \(m_{[B,X]}\), the inversion \(\inv_{[B,X]}\) and the action
	\[
		{\alpha_{[B,X]}\colon [B,X]\times B\to [B,X]}
	\]
	as the unique morphisms for which
	\begin{align}
		\eval\circ(m_{[B,X]}\times 1_B)      & =m_X\circ\bigl(\eval\circ(\pi_1,\pi_3),\eval\circ(\pi_2,\pi_3)\bigr),\label{eq:multBX} \\
		\eval\circ(\inv_{[B,X]}\times 1_B)   & =\inv_X\circ\eval,\label{eq:invBX}                                                     \\
		\eval\circ(\alpha_{[B,X]}\times 1_B) & =\eval\circ\bigl(\pi_1,m_B\circ(\pi_3,\pi_2)\bigr)\label{eq:actBX}
	\end{align}
	as morphisms to \(X\) from \([B,X]\times [B,X]\times B\), \([B,X]\times B\) and \({[B,X]\times B\times B}\), respectively, while the unit of \([B,X]\) is the unique morphism \(0\to [B,X]\). In terms of elements, for \(h\), \(h'\) in \([B,X]\) and \(b\), \(x\) in \(B\),
	\[
		(hh')(x)=h(x)h'(x),\qquad h^{-1}(x)=h(x)^{-1},\qquad ({}^{b}h)(x)=h(xb).
	\]
	The three right-hand sides vanish on \((0,1_B)\): for~\eqref{eq:multBX} and~\eqref{eq:invBX} this happens because \(\eval\circ(0,1_B)=0\) by Lemma~\ref{lemma:halfsmashadjunction}, while \(m_X\) and \(\inv_X\) preserve the unit; for~\eqref{eq:actBX} because, moreover, \(m_B\circ(1_B,0)=1_B\).

	The internal group axioms~\eqref{eq:internalgroup} for \([B,X]\) follow from those for \(X\): for each axiom, the two morphisms \(u\), \(v\colon U\to [B,X]\) to be compared satisfy
	\[
		\eval\circ(u\times 1_B)=\eval\circ(v\times 1_B)\text{,}
	\]
	by~\eqref{eq:multBX}, \eqref{eq:invBX} and the corresponding axiom for \(X\). In the same way, Condition~\ref{act:mult} for \(\alpha_{[B,X]}\) follows from~\eqref{eq:multBX} and~\eqref{eq:actBX}, and Condition~\ref{act:unit} is a consequence of the unit law \(m_B\circ(1_B,0)=1_B\). For Condition~\ref{act:assoc} we find, as morphisms \({[B,X]\times B\times B\times B\to X}\),
	\begin{align*}
		 & \eval\circ\bigl((\alpha_{[B,X]}\circ(\alpha_{[B,X]}\times 1_B))\times 1_B\bigr)                   \\
		 & \qquad=\eval\circ\bigl(\pi_1,m_B\circ(\pi_3,\pi_2)\bigr)\circ(\alpha_{[B,X]}\times 1_B\times 1_B) \\
		 & \qquad=\eval\circ(\alpha_{[B,X]}\times 1_B)\circ\bigl(\pi_1,\pi_2,m_B\circ(\pi_4,\pi_3)\bigr)     \\
		 & \qquad=\eval\circ\bigl(\pi_1,m_B\circ(m_B\circ(\pi_4,\pi_3),\pi_2)\bigr)
		\intertext{and}
		 & \eval\circ\bigl((\alpha_{[B,X]}\circ(\pi_1,m_B\circ(\pi_3,\pi_2)))\times 1_B\bigr)                \\
		 & \qquad=\eval\circ(\alpha_{[B,X]}\times 1_B)\circ\bigl(\pi_1,m_B\circ(\pi_3,\pi_2),\pi_4\bigr)     \\
		 & \qquad=\eval\circ\bigl(\pi_1,m_B\circ(\pi_4,m_B\circ(\pi_3,\pi_2))\bigr),
	\end{align*}
	which agree because \(m_B\) is associative. In terms of elements, both send \((h,b',b,x)\) to \(h(xbb')\). Note that the order of the factors in~\eqref{eq:actBX} matters here: letting \(b\) act by \(x\mapsto h(bx)\) would not satisfy Condition~\ref{act:assoc}, unless \(B\) is commutative.

	\emph{Step 2.} As \(([B,X],\alpha_{[B,X]})\) is a \(B\)-action, we may consider the semidirect product \([B,X]\rtimes B\) of Definition~\ref{def:actionOfInerGroups}. Its underlying object is the product \({[B,X]\times B}\) in~\(\X\), and its multiplication~\eqref{eq:semidirect} is given by \((h,b)(h',b')=(h\,{}^{b}h',bb')\).

	\emph{Step 3.} We obtain a split extension in \(\Gp(\X)\)
	\[
		\begin{tikzcd}
			{[B,X]} \arrow[rr,"j_X",{Triangle[open,reversed]}->]&&{[B,X]}\rtimes B\arrow[rr,-{Triangle[open]},"p_X",shift left]
			&&B\arrow[ll,tail,shift left,"s_X"]
		\end{tikzcd}
	\]
	where \(j_X\coloneq(1_{[B,X]},0)\), \(p_X\coloneq\pi_2\) and \(s_X\coloneq(0,1_B)\). Indeed, these three morphisms are morphisms of internal groups by Definition~\ref{def:actionOfInerGroups}, and \(p_X\circ s_X=1_B\). The morphism \(j_X\) is the kernel of \(p_X\) in \(\X\), hence also in \(\Gp(\X)\). Finally, \(p_X\) is the cokernel of \(j_X\), because \(\Gp(\X)\) is a pointed protomodular category~\cite[Example~3.1.16]{malhomsem}, where every split epimorphism is the cokernel of its kernel. The other product projection \(\pi_{[B,X]}\coloneq \pi_1\colon [B,X]\times B\to [B,X]\) is a morphism of \(\X\) but in general not of \(\Gp(\X)\).

	\emph{Step 4.} We define the morphism
	\[
		\varepsilon_X\coloneq \eval\circ (1_{[B,X]},0_{[B,X],B})\colon [B,X]\to X,
	\]
	which in terms of elements evaluates \(h\) at the unit of \(B\). It is a morphism of internal groups, because by~\eqref{eq:multBX},
	\[
		\varepsilon_X\circ m_{[B,X]}=\eval\circ(m_{[B,X]}\times 1_B)\circ(\pi_1,\pi_2,0)=m_X\circ(\varepsilon_X\times \varepsilon_X).
	\]
	Moreover, by~\eqref{eq:actBX} and the unit law \(m_B\circ(0,1_B)=1_B\),
	\begin{equation}\label{eq:epsalpha}
		\varepsilon_X\circ \alpha_{[B,X]}=\eval\circ(\alpha_{[B,X]}\times 1_B)\circ(\pi_1,\pi_2,0)=\eval\circ\bigl(\pi_1,m_B\circ(0,\pi_2)\bigr)=\eval.
	\end{equation}

	\emph{Step 5.} An object of the comma category \((K_B\downarrow X)\) is a pair \((E,f)\) where \(E=(A\rker G\Splitepi B)\) is a split extension over \(B\) in \(\Gp(\X)\), with kernel \(j\), split epimorphism \(p\) and section \(s\), and where \(f\colon A\to X\) is a morphism of internal groups. We claim that the split extension of Step~3, together with \(\varepsilon_X\), is a terminal object. So we have to prove that, for any \((E,f)\), there is a unique morphism of split extensions \((\phi_A,\phi_G)\) as in the diagram
	\[
		\begin{tikzcd}
			&&A \arrow[lld,"f"']\arrow[rr,"j",{Triangle[open,reversed]}->]\arrow[dd,dashed,"\phi_A"]&&G\arrow[dd,dashed,"\phi_G"]\arrow[rr,-{Triangle[open]},"p",shift left]
			&&B\arrow[ll,tail,shift left,"s"]\arrow[dd,equal]\\
			X&&&&&&\\
			&&{[B,X]}\arrow[llu,"\varepsilon_X"] \arrow[rr,"j_X",{Triangle[open,reversed]}->]&&{[B,X]}\rtimes B
			\arrow[rr,-{Triangle[open]},"p_X",shift left]
			&&B\arrow[ll,tail,shift left,"s_X"]
		\end{tikzcd}
	\]
	such that \(\varepsilon_X\circ \phi_A=f\). Let \(\alpha_A\colon A\times B\to A\) be the conjugation action of Lemma~\ref{lemma:CAction}~(3), which in terms of elements sends \((a,b)\) to \(s(b)as(b)^{-1}\); it satisfies Conditions~\ref{act:mult}--\ref{act:unit} since \(s\) is a morphism of internal groups. By Lemma~\ref{lemma:CAction}~(4), the morphism \((q,p)\colon G\to A\rtimes B\) is an isomorphism of internal groups, and it is compatible with the kernels, the projections to \(B\) and the sections. Hence we may, and do, assume that \(G=A\rtimes B\), with \(j=(1_A,0)\), \(p=\pi_2\) and \(s=(0,1_B)\).

	\emph{Step 6.} We first prove uniqueness. Let \((\phi_A,\phi_G)\) be a morphism of split extensions as above, such that \(\varepsilon_X\circ \phi_A=f\). By Lemma~\ref{lemma:CAction}~(5), the morphism \(\phi_A\) is equivariant: \(\phi_A\circ \alpha_A=\alpha_{[B,X]}\circ (\phi_A\times 1_B)\). Together with~\eqref{eq:epsalpha}, this gives
	\[
		\eval\circ(\phi_A\times 1_B)=\varepsilon_X\circ \alpha_{[B,X]}\circ(\phi_A\times 1_B)=\varepsilon_X\circ \phi_A\circ \alpha_A=f\circ \alpha_A.
	\]
	In other words, the diagram
	\begin{equation}\label{equation:diagramphiACC}
		\begin{tikzcd}
			B\arrow[r,"{(0,1_B)}",tail] & A\times B\arrow[r,"\alpha_A"]\arrow[d,dashed,"\phi_A\times 1_B"'] & A\arrow[d,"f"]\\
			& {[B,X]}\times B\arrow[r,"\eval"'] & X
		\end{tikzcd}
	\end{equation}
	commutes, which determines \(\phi_A\) by the universal property of the half-smash hom. Then \(\phi_G\) is determined as well: since \(m_{A\rtimes B}\circ(j\circ \pi_1,s\circ \pi_2)=1_{A\rtimes B}\), and since \(\phi_G\) is a morphism of internal groups such that \(\phi_G\circ j=j_X\circ \phi_A\) and \(\phi_G\circ s=s_X\), we find
	\[
		\phi_G=m_{[B,X]\rtimes B}\circ(j_X\circ \phi_A\circ \pi_1,s_X\circ \pi_2)=\phi_A\times 1_B.
	\]

	For the existence, note that \(f\circ \alpha_A\circ(0,1_B)=0\), so that Diagram~\eqref{equation:diagramphiACC} does indeed define a morphism \(\phi_A\colon A\to [B,X]\) of \(\X\); in terms of elements, \(\phi_A(a)(x)=f({}^{x}a)\). We put \(\phi_G\coloneq \phi_A\times 1_B\) and check that this gives a morphism in the comma category.
	\begin{itemize}
		\item \(\phi_A\) is a morphism of internal groups: by Condition~\ref{act:mult} for \(\alpha_A\) and by~\eqref{eq:multBX},
		      \begin{align*}
			      \eval\circ\bigl((\phi_A\circ m_A)\times 1_B\bigr) & =f\circ \alpha_A\circ(m_A\times 1_B)                                                     \\
			                                                        & =m_X\circ\bigl(f\circ \alpha_A\circ(\pi_1,\pi_3),f\circ \alpha_A\circ(\pi_2,\pi_3)\bigr) \\
			                                                        & =m_X\circ\bigl(\eval\circ(\pi_1,\pi_3),\eval\circ(\pi_2,\pi_3)\bigr)                     \\
			                                                        & \qquad\circ(\phi_A\times \phi_A\times 1_B)                                               \\
			                                                        & =\eval\circ\bigl((m_{[B,X]}\circ(\phi_A\times \phi_A))\times 1_B\bigr).
		      \end{align*}
		\item \(\phi_A\) is equivariant: by Condition~\ref{act:assoc} for \(\alpha_A\) and by~\eqref{eq:actBX},
		      \begin{align*}
			      \eval\circ\bigl((\phi_A\circ \alpha_A)\times 1_B\bigr) & =f\circ \alpha_A\circ(\alpha_A\times 1_B)                                           \\
			                                                             & =f\circ \alpha_A\circ\bigl(\pi_1,m_B\circ(\pi_3,\pi_2)\bigr)                        \\
			                                                             & =\eval\circ\bigl(\pi_1,m_B\circ(\pi_3,\pi_2)\bigr)\circ(\phi_A\times 1_B\times 1_B) \\
			                                                             & =\eval\circ\bigl((\alpha_{[B,X]}\circ(\phi_A\times 1_B))\times 1_B\bigr).
		      \end{align*}
		      In terms of elements, both \(\phi_A({}^{b}a)\) and \({}^{b}\phi_A(a)\) send \(x\) to \(f({}^{xb}a)\).
		\item \(\phi_G=\phi_A\times 1_B\) is a morphism of internal groups \(A\rtimes B\to [B,X]\rtimes B\): this follows from the previous two points and the definition~\eqref{eq:semidirect} of the multiplication of a semidirect product. It is clear that \(\phi_G\circ j=j_X\circ \phi_A\), that \(p_X\circ \phi_G=p\) and that \(\phi_G\circ s=s_X\).
		\item \(\varepsilon_X\circ \phi_A=\eval\circ(\phi_A\times 1_B)\circ(1_A,0)=f\circ \alpha_A\circ(1_A,0)=f\), by Condition~\ref{act:unit} for \(\alpha_A\).\qedhere
	\end{itemize}
\end{proof}

\begin{remark}
	Let \(\X\) be finitely complete and let \(B\in\Gp(\X)\) be exponentiable in~\(\X\). By Lemma~\ref{lemma:CCPointedeSmash}, the half-smash hom from \((B,e_B)\) to \((A,e_A)\) in \(T/\X\) is the exponential \(A^B\). So, by Lemma~\ref{theo:Elementwise} applied in \(T/\X\), the kernel of \(R_B(A)\) is \(A^B\) with the pointwise group structure~\eqref{eq:multBX}--\eqref{eq:invBX} and the action~\eqref{eq:actBX} of \(B\) by right translation, and the wreath product \(A\wr B=A^B\rtimes B\) is the product \(A^B\times B\) in \(\X\), with the multiplication~\eqref{eq:semidirect}.
\end{remark}

\begin{corollary}\label{cor:sufficientConditions}
	Let \(\X\) be a finitely complete category and let \(B\in \Gp(\X)\). Then \(B\) is algebraically exponentiable in \(\Gp(\X)\) if one of the following holds:
	\begin{enumerate}
		\item \(B\) is exponentiable in \(\X\);
		\item \(\X\) is pointed and \(B\) is half-smash exponentiable in \(\X\);
		\item \((B,e_B)\) is half-smash exponentiable in \(T/\X\).
	\end{enumerate}
\end{corollary}
\begin{proof}
	Condition~(1) implies~(3) by Lemma~\ref{lemma:CCPointedeSmash}, and (2) is the special case of~(3) where \(\X\) is pointed, since then \(T/\X\cong\X\). If (3) holds, then Lemma~\ref{theo:Elementwise}, applied to the pointed category \(T/\X\), shows that \((B,e_B)\) is algebraically exponentiable in \(\Gp(T/\X)\), which we identified with \(\Gp(\X)\) after Lemma~\ref{lemma:internalGroupsCoincide}.
\end{proof}

\begin{corollary}\label{cor:sufficientConditionLACC}
	For a finitely complete category \(\X\), the category \(\Gp(\X)\) is \LACC\ if each of its objects satisfies one of the conditions of Corollary~\ref{cor:sufficientConditions}.
\end{corollary}
\begin{proof}
	By Corollary~\ref{cor:sufficientConditions}, every object of \(\Gp(\X)\) is algebraically exponentiable. Since \(\Gp(\X)\) is protomodular~\cite[Example~3.1.16]{malhomsem}, it follows that every change-of-base functor between categories of points in \(\Gp(\X)\) has a right adjoint as well~\cite[Theorem~5.1]{Gray1}.
\end{proof}

\section{The crude embedding theorem}\label{sec:crude}
In this section, let \(\C\) be a semi-abelian category.

\begin{lemma}
	For any object \(B\in \C\), the forgetful functor
	\[P_B\colon\SpEx_B(\C)\to \Ex_B(\C)\colon (A\rker G\Splitepi
		B)\mapsto (A\rker G\rcoker B) \] has a left adjoint \(M_B\colon\Ex_B(\C)\to \SpEx_B(\C)\), defined as
	\[
		(A\rker
		G\overset{p}{\rcoker} B)\mapsto \bigl(
		\Ker\langle p,1_B\rangle\rker
		\begin{tikzcd}G+B\arrow[r,shift left,-{Triangle[open]},"{\langle p,1_B\rangle}"] &B\arrow[l,tail,shift left]
			\end{tikzcd}\bigr),
	\]
	where \(G+B\) is the coproduct in \(\C\).
\end{lemma}
\begin{proof}
	See~\cite[Section~3.2]{BXTkrasner}.
\end{proof}

As a reminder, when \(B\) is algebraically exponentiable---for instance, when \(\C\) is \LACC---we have the functors
\begin{alignat*}{2}
	K_B & \colon \SpEx_B(\C)\to \C\colon        &  & \bigl(A\rker G\Splitepi B\bigr)\mapsto A\text{,}                                                                   \\
	R_B & \colon \C\to \SpEx_B(\C)\colon        &  & A\mapsto \bigl(K_BR_B(A)\rker A\wr B\Splitepi B\bigr)                                                              \\
	\intertext{and }
	M_B & \colon \Ex_B(\C)\to \SpEx_B(\C)\colon &  & \bigl(A\rker G\overset{p}{\rcoker} B\bigr)\mapsto \bigl(\Ker\langle p,1_B\rangle\rker G+B\Splitepi B\bigr)\text{,} \\
	P_B & \colon \SpEx_B(\C)\to \Ex_B(\C)\colon &  & \bigl(A\rker G\Splitepi B\bigr)\mapsto \bigl(A\rker G\rcoker B\bigr)\text{,}
\end{alignat*}
where \(K_B\dashv R_B\) and \(M_B\dashv P_B\). The functor \(K_BR_B\colon \C\to\C\) is right adjoint to the half-cosmash product \(B\flat(-)=K_BF_B\) (Remark~\ref{rem:flat}). For groups, \(K_BR_B(A)\) is the group \(A^B\) of all functions \(B\to A\). For internal groups in a base category as in Corollary~\ref{cor:sufficientConditions}, it is the internal group \([B,A]\) of Lemma~\ref{theo:Elementwise}, computed in the category of pointed objects, which is the exponential \(A^B\) when \(B\) is exponentiable in the base category, but not in general (see Section~\ref{sec:final}~(4)).

\begin{remark}[\text{\cite{BXTkrasner} and \cite[Remark~3.2]{KKPCM}}]
	\label{rem:crude}
	Let \(\C\) be a semi-abelian category which is \LACC, let \(E=\bigl(A\rker G\overset{p}{\rcoker} B\bigr)\) be an extension in \(\C\), and write \(N\coloneq K_BM_B(E)=\Ker\langle p,1_B\rangle\). Consider the diagram
	\[
		\begin{tikzcd}[column sep=2.2em,row sep=2em]
			A\arrow[r,{Triangle[open,reversed]}->]\arrow[d,"\iota"',tail]
			&G\arrow[d,tail]\arrow[r,-{Triangle[open]},"p"]
			&B\arrow[d,equal]&[-1em] E&[-1.2em] \Ex_B(\C)\\
			N\arrow[r,{Triangle[open,reversed]}->]\arrow[d,"\eta"',tail]
			&G+B\arrow[d,tail]\arrow[r,-{Triangle[open]}, shift left, "{\langle p,1_B\rangle}"]
			&B\arrow[l,shift left,tail]\arrow[d,equal]& M_B(E)&\SpEx_B(\C)\\
			K_BR_B(N)\arrow[r,{Triangle[open,reversed]}->]\arrow[d,equal]
			&N\wr B\arrow[r,-{Triangle[open]}, shift left]\arrow[d,equal]
			&B\arrow[l,shift left,tail]\arrow[d,equal]&R_BK_BM_B(E)&\SpEx_B(\C)\\
			K_BR_B(N)\arrow[r,{Triangle[open,reversed]}->]\arrow[d,dashed,"K_BR_B(\chi)"']
			&N\wr B\arrow[r,-{Triangle[open]}]\arrow[d,dashed]
			&B\arrow[d,equal]&P_BR_BK_BM_B(E)&\Ex_B(\C)\\
			K_BR_B(A)\arrow[r,{Triangle[open,reversed]}->]
			&A\wr B\arrow[r,-{Triangle[open]}]
			&B&P_BR_B(A)&\Ex_B(\C)
		\end{tikzcd}
	\]
	in which the dashed arrows depend on the choice of a morphism \(\chi\colon N\to A\). The first morphism of extensions is the unit of the adjunction \(M_B\dashv P_B\) at \(E\), and the second one is the unit of the adjunction \(K_B\dashv R_B\) at \(M_B(E)\). Their composite is the \defn{crude embedding} of~\cite[Theorem~3.3]{BXTkrasner}, which embeds the extension \(E\) into \(P_BR_BK_BM_B(E)\), so \(G\) into the wreath product \(N\wr B\). It is available in any semi-abelian category which is \LACC. Unlike a Kaluzhnin--Krasner embedding, however, it does not embed \(G\) into the wreath product \(A\wr B\), but into a wreath product whose first factor \(N\) depends on the extension \(E\) itself, and not only on \(A\) and~\(B\).

	By the two adjunctions, the morphisms of extensions \(E\to P_BR_B(A)\) which are the identity on \(B\) correspond bijectively to the morphisms \(\chi\colon N\to A\) of \(\C\): the morphism of extensions which corresponds to \(\chi\) is the composite of the crude embedding with \(P_BR_B(\chi)\), as in the diagram. So finding a Kaluzhnin--Krasner embedding for \(E\) amounts to finding a suitable morphism \(\chi\). There is no canonical choice for it: in Theorem~\ref{theo:KKforhalf}, the embedding depends on a section of \(p\) in the base category.

	For groups, fix a section \(s\colon B \to G\) of \(p\) in \(\Set\) such that \(s(e)=e\). Let us write \(\overline{b}\) for an element \(b\) of \(B\), viewed as an element of the free product \(G+B\). Then the group \(N\) is generated by the elements \(\overline{b}\,g\,\overline{b\,p(g)}^{-1}\) for \(b\in B\) and \(g\in G\), and the morphism \(\chi\) which corresponds to the embedding \(\phi_G\) of Theorem~\ref{theo:KKforhalf} is determined by
	\[
		\chi\bigl(\overline{b}\,g\,\overline{b\,p(g)}^{-1}\bigr)=s(b)\,g\,s(b\,p(g))^{-1}=\psi_G(g,b).
	\]
	In particular, \(\chi(\overline{b}\,a\,\overline{b}^{-1})=s(b)\,a\,s(b)^{-1}\) for \(a\in A\). The morphism \(\chi\) is not injective, but the induced morphism of extensions \(E\to P_BR_B(A)\) is a monomorphism.

	In an arbitrary semi-abelian category which is \LACC, it is not clear how to construct such a morphism \(\chi\). In~\cite{KKPCM}, the authors managed to do it for precrossed modules, but not for crossed modules. Both of these are categories of internal groups in a cartesian closed category: precrossed modules are the internal groups in the category of reflexive graphs, and crossed modules are the internal groups in the category of small categories. Hence Corollary~\ref{KaluzhninCC}, which we prove in the next section, gives a Kaluzhnin--Krasner embedding for those extensions of precrossed modules, and of crossed modules, whose cokernel admits a section in the base category: a morphism of reflexive graphs, or a functor, respectively. Note that such a section does not have to exist. For instance, the extension of crossed modules
	\[
		(\Z\to 0)\rker (\Z\to 0)\rcoker (\Z/2\Z\to 0)
	\]
	corresponds to the quotient \(\Z\to \Z/2\Z\), where both groups are viewed as categories with a single object. A functor \(\Z/2\Z\to \Z\) is a morphism of monoids, so it is trivial, and cannot be a section.
\end{remark}

\section{General Kaluzhnin--Krasner theorem}\label{sec:KK}
We now prove the main result of this article, first for pointed categories (Theorem~\ref{theo:KKforhalf}), and then in general (Corollaries~\ref{corol:KKalgemeenst} and~\ref{KaluzhninCC}).

\begin{theorem}\label{theo:KKforhalf}
	Let \(\X\) be a pointed finitely complete category, and let \(B\) be an internal group in \(\X\) which is half-smash exponentiable in \(\X\). Let
	\[
		\begin{tikzcd}
			A\arrow[r,"j",{Triangle[open,reversed]}->]&G\arrow[r,"p",-{Triangle[open]}]&B
		\end{tikzcd}
	\]
	be an extension in \(\Gp(\X)\) such that \(p\) admits a section \(s\colon B\to G\) in \(\X\). Then there is a monomorphism \((\phi_A,\phi_G)\) of extensions
	\begin{equation}\label{diag:KKfromLACCFunctionSpaceCC}
		\begin{tikzcd}
			A
			\arrow[rr,"j",{Triangle[open,reversed]}->]\arrow[dd,"\phi_A"',tail]&&G\arrow[dd,"\phi_G",tail]\arrow[rr,-{Triangle[open]},"p"]
			&&B\arrow[dd,equal]\\
			&&&&\\
			{[B,A]} \arrow[rr,"j_A",{Triangle[open,reversed]}->]&&{[B,A]}\rtimes B
			\arrow[rr,-{Triangle[open]},"p_A",shift left]
			&&B\arrow[ll,tail,shift left,"s_A"]
		\end{tikzcd}
	\end{equation}
	in \(\Gp(\X)\), whose codomain is the split extension \(R_B(A)\) of Lemma~\ref{theo:Elementwise}. In particular, \(G\) embeds (as a subobject) into the wreath product \(A\wr B=[B,A]\rtimes B\).
\end{theorem}
\begin{proof}
	Recall from the proof of Lemma~\ref{theo:Elementwise} that \([B,A]\) is an internal group with a \(B\)-action, that \(j_A=(1_{[B,A]},0)\), \(p_A=\pi_2\) and \(s_A=(0,1_B)\), and that we have the morphism \(\varepsilon_A=\eval\circ(1_{[B,A]},0)\colon [B,A]\to A\). Let \(q\colon G\to A\) and \(\alpha\colon A\times B\to A\) be the morphisms of \(\X\) which Lemma~\ref{lemma:CAction} associates with the section \(s\); in terms of elements, \(q(g)=g\,s(p(g))^{-1}\) and \(\alpha(a,b)=s(b)\,a\,s(b)^{-1}\). Note that \(s\circ e_B=e_G\), because \(\X\) is pointed.

	\emph{Step 1.} We define a morphism \(\psi_G\colon G\times B\to A\) of \(\X\) which in terms of elements is given by \(\psi_G(g,b)=s(b)\,g\,s(b\,p(g))^{-1}\). Consider the morphism
	\begin{equation}\label{equation:psi'}
		\psi_G'\coloneq m_G\circ\bigl(m_G\circ(s\circ \pi_2,\pi_1),\inv_G\circ s\circ m_B\circ(\pi_2,p\circ \pi_1)\bigr)\colon G\times B\to G.
	\end{equation}
	Since \(p\) is a morphism of internal groups and \(p\circ s=1_B\), we find
	\[
		p\circ \psi_G'=m_B\circ(1_B,\inv_B)\circ m_B\circ(\pi_2,p\circ \pi_1)=0,
	\]
	so that \(\psi_G'\) factors through the kernel \(j\) of \(p\) by Lemma~\ref{lemma:kernel}: there is a unique \(\psi_G\colon G\times B\to A\) such that \(j\circ \psi_G=\psi_G'\):
	\[
		\begin{tikzcd}
			&&G\times B\arrow[d,"\psi'_G"]\arrow[dll,dashed,"\psi_G"']&&\\
			A\arrow[rr,"j",{Triangle[open,reversed]}->]&&G\arrow[rr,-{Triangle[open]},"p",shift left]
			&&B.\arrow[ll,tail,shift left,"s"]
		\end{tikzcd}
	\]
	Comparing~\eqref{equation:psi'} with the formulas in Lemma~\ref{lemma:CAction}, and using that \(p\circ j=0\) and \(s\circ e_B=e_G\), we see that
	\begin{equation}\label{equation:diaspiG}
		\psi_G\circ(j\times 1_B)=\alpha,\qquad \psi_G\circ(1_G,0)=q\qquad\text{and}\qquad \psi_G\circ(0,1_B)=0.
	\end{equation}
	In terms of elements, this means that \(\psi_G(a,b)=s(b)\,a\,s(b)^{-1}\), that \(\psi_G(g,e)=g\,s(p(g))^{-1}\) and that \(\psi_G(e,b)=s(b)s(b)^{-1}=e\).

	\emph{Step 2.} By the third equality in~\eqref{equation:diaspiG} and the universal property of the half-smash hom, there is a unique morphism \(\phi_G'\colon G\to [B,A]\) of \(\X\) such that
	\begin{equation}\label{equation:diaphiA}
		\eval\circ(\phi_G'\times 1_B)=\psi_G,
	\end{equation}
	as in the diagram
	\[
		\begin{tikzcd}
			B\arrow[r,"{(0,1_B)}",tail] & G\times B\arrow[d,dashed,"\phi_G'\times 1_B"']\arrow[dr,"\psi_G"] & \\
			& {[B,A]}\times B\arrow[r,"\eval"'] & A\text{.}
		\end{tikzcd}
	\]
	We put
	\[
		\phi_G\coloneq(\phi_G',p)\colon G\to [B,A]\times B\qquad\text{and}\qquad \phi_A\coloneq \phi_G'\circ j\colon A\to [B,A].
	\]
	In terms of elements, \(\phi_G(g)=(h_g,p(g))\) where \(h_g(b)=s(b)\,g\,s(b\,p(g))^{-1}\), as in the classical Kaluzhnin--Krasner embedding. By the first equality in~\eqref{equation:diaspiG}, the morphism \(\phi_A\) is determined by \(\eval\circ(\phi_A\times 1_B)=\alpha\). Diagram~\eqref{diag:KKfromLACCFunctionSpaceCC} commutes, since \(\phi_G\circ j=(\phi_A,0)=j_A\circ \phi_A\) and \(p_A\circ \phi_G=p\).

	\emph{Step 3.} We prove that \(\phi_G\) is a morphism of internal groups \(G\to [B,A]\rtimes B\). In terms of elements, by the definition~\eqref{eq:semidirect} of the multiplication of \([B,A]\rtimes B\), we have
	\begin{align*}
		\phi_G(gg')         & =\bigl(h_{gg'},p(gg')\bigr),                                                              \\
		\phi_G(g)\phi_G(g') & =\bigl(h_g,p(g)\bigr)\bigl(h_{g'},p(g')\bigr)=\bigl(h_g\,{}^{p(g)}h_{g'},p(g)p(g')\bigr).
	\end{align*}
	Since \(p\) is a group morphism, it suffices to prove that \(h_{gg'}=h_g\,{}^{p(g)}h_{g'}\). Recall from~\eqref{eq:actBX} that \(({}^{c}h)(b)=h(bc)\). Hence
	\begin{align*}
		h_{gg'}(b) & =s(b)\,gg'\,s\bigl(b\,p(gg')\bigr)^{-1}                                                     \\
		           & =s(b)\,g\,s\bigl(b\,p(g)\bigr)^{-1}s\bigl(b\,p(g)\bigr)\,g'\,s\bigl(b\,p(g)p(g')\bigr)^{-1} \\
		           & =h_{g}(b)\,h_{g'}\bigl(b\,p(g)\bigr)=h_{g}(b)\,({}^{p(g)}h_{g'})(b).
	\end{align*}
	As explained in Section~\ref{sec:definitions}, this computation in terms of elements is valid in any category with finite products: taking for \(g\), \(g'\) and \(b\) the product projections of \(G\times G\times B\), it says that the two morphisms \(G\times G\to [B,A]\) to be compared become equal after applying \(\eval\circ(-\times 1_B)\), so that they are equal by Lemma~\ref{lemma:halfsmashadjunction}. Appendix~\ref{app:step3} spells out this argument in terms of morphisms. So \(\phi_G\) is a morphism of internal groups. Then \(\phi_A\) is one as well, because \(j_A\circ \phi_A=\phi_G\circ j\) is one, while \(j_A\) is a monomorphism and a morphism of internal groups.

	\emph{Step 4.} It remains to prove that \(\phi_A\) and \(\phi_G\) are monomorphisms. By~\eqref{equation:diaphiA} and the second equality in~\eqref{equation:diaspiG},
	\[
		\varepsilon_A\circ \phi_G'=\eval\circ(\phi_G'\times 1_B)\circ(1_G,0)=\psi_G\circ(1_G,0)=q.
	\]
	Hence \((\varepsilon_A\times 1_B)\circ \phi_G=(q,p)\), which is an isomorphism in \(\X\) by Lemma~\ref{lemma:CAction}~(2). So \(\phi_G\) is a monomorphism in \(\X\), and thus also in \(\Gp(\X)\). Finally, \(\phi_A\) is a monomorphism because \(j_A\circ \phi_A=\phi_G\circ j\) is one.
\end{proof}

\begin{remark}\label{rem:unit}
	When the section \(s\) in Theorem~\ref{theo:KKforhalf} is a morphism of internal groups, the monomorphism \((\phi_A,\phi_G)\) is the unit of the adjunction \(K_B\dashv R_B\) of Lemma~\ref{theo:Elementwise} at the split extension \(A\rker G\Splitepi B\), as in the case of groups. Indeed, by Steps~5 and~6 of the proof of Lemma~\ref{theo:Elementwise}, this unit is the unique morphism of split extensions \((\phi_A,\phi_G)\) to \(R_B(A)\) such that \(\varepsilon_A\circ \phi_A=1_A\). Our \((\phi_A,\phi_G)\) is a morphism of split extensions, because in terms of elements \(h_{s(c)}(b)=s(b)\,s(c)\,s(bc)^{-1}=e\) for all \(b\) and~\(c\), so that \(\phi_G\circ s=(0,1_B)=s_A\). Moreover, \(\varepsilon_A\circ \phi_A=\varepsilon_A\circ \phi_G'\circ j=q\circ j=1_A\) by Step~4 and Lemma~\ref{lemma:CAction}~(1).
\end{remark}

\begin{remark}\label{rem:splitmono}
	The proof of Theorem~\ref{theo:KKforhalf} shows more than injectivity: the morphism \((q,p)^{-1}\circ(\varepsilon_A\times 1_B)\colon [B,A]\rtimes B\to G\) of \(\X\) is a retraction of \(\phi_G\). So \(\phi_G\) is a split monomorphism in \(\X\), hence a regular monomorphism in \(\X\), and \(G\) is a retract in \(\X\) of the wreath product \(A\wr B\). This matters when monomorphisms in \(\X\) need not be regular. For instance, for topological groups (via Corollary~\ref{corol:KKalgemeenst} below), \(\phi_G\) is not merely an injective continuous homomorphism, but an embedding of topological spaces.
\end{remark}

Theorem~\ref{theo:KKforhalf} also applies to categories which are not pointed, via their categories of pointed objects. Here we have to take into account that a section of \(p\) in \(\X\) need not preserve the unit.

\begin{corollary}\label{corol:KKalgemeenst}
	Let \(\X\) be a finitely complete category, and let \(B\) be an internal group in \(\X\). Suppose that \(B\) is exponentiable in \(\X\) or, more generally, that \((B,e_B)\) is half-smash exponentiable in \(T/\X\). Let
	\[
		\begin{tikzcd}
			A\arrow[r,"j",{Triangle[open,reversed]}->]&G\arrow[r,"p",-{Triangle[open]}]&B
		\end{tikzcd}
	\]
	be an extension in \(\Gp(\X)\) such that \(p\) admits a section \(s\colon B\to G\) in \(\X\). Then there is a monomorphism of extensions~\eqref{diag:KKfromLACCFunctionSpaceCC} in \(\Gp(\X)\), where \([B,A]\) now denotes the object of \(\X\) underlying the half-smash hom \([(B,e_B),(A,e_A)]\) in \(T/\X\), obtained as the exponential \(A^B\) when \(B\) is exponentiable in \(\X\). In particular, \(G\) embeds into the wreath product \(A\wr B=[B,A]\rtimes B\).
\end{corollary}
\begin{proof}
	If \(B\) is exponentiable in \(\X\), then \((B,e_B)\) is half-smash exponentiable in \(T/\X\) by Lemma~\ref{lemma:CCPointedeSmash}, and \([(B,e_B),(A,e_A)]\) has \(A^B\) as underlying object. The category \(T/\X\) is pointed and finitely complete, and by Lemma~\ref{lemma:internalGroupsCoincide} the given extension is an extension in \(\Gp(T/\X)\). The morphism \(s\), however, need not be a morphism \((B,e_B)\to (G,e_G)\) of \(T/\X\), since \(s\circ e_B\) may be different from \(e_G\). We replace it by the morphism
	\[
		s'\coloneq m_G\circ(s,\inv_G\circ s\circ e_B\circ \bang_B)\colon B\to G,
	\]
	which in terms of elements is given by \(s'(b)=s(b)\,s(e)^{-1}\). Since \(p\) is a morphism of internal groups and \(p\circ s=1_B\), we have
	\[
		p\circ s'=m_B\circ(1_B,\inv_B\circ e_B\circ \bang_B)=m_B\circ(1_B,e_B\circ \bang_B)=1_B,
	\]
	while \(\bang_B\circ e_B=1_T\) implies that
	\[
		s'\circ e_B=m_G\circ(1_G,\inv_G)\circ s\circ e_B=e_G\circ \bang_G\circ s\circ e_B=e_G.
	\]
	So \(s'\) is a section of \(p\) in \(T/\X\), and Theorem~\ref{theo:KKforhalf}, applied to the category \(T/\X\) and the section \(s'\), yields a monomorphism of extensions in \(\Gp(T/\X)=\Gp(\X)\). In terms of elements, this monomorphism sends \(g\) to \((h_g,p(g))\), where \(h_g(b)=s'(b)\,g\,s'(b\,p(g))^{-1}\).
\end{proof}

When \(\X\) is pointed, the functor \(T/\X\to \X\) is an isomorphism, and Corollary~\ref{corol:KKalgemeenst} is Theorem~\ref{theo:KKforhalf} itself.

\begin{corollary}\label{KaluzhninCC}
	Let \(\X\) be a finitely complete category such that \(T/\X\) is half-smash closed; for instance, \(\X\) may be cartesian closed, or pointed and half-smash closed. Then for every extension \(A\rker G\rcoker B\) in \(\Gp(\X)\) whose cokernel \(p\colon G\to B\) admits a section in \(\X\), there is a monomorphism of extensions as in~\eqref{diag:KKfromLACCFunctionSpaceCC}. In particular, \(G\) embeds into the wreath product \(A\wr B\).
\end{corollary}
\begin{proof}
	Since \(T/\X\) is half-smash closed, the pointed object \((B,e_B)\) is half-smash exponentiable in \(T/\X\), so that Corollary~\ref{corol:KKalgemeenst} applies. When \(\X\) is cartesian closed, \(T/\X\) is half-smash closed by Lemma~\ref{lemma:CCPointedeSmash}, and when \(\X\) is pointed, \(T/\X\) is isomorphic to~\(\X\).
\end{proof}

\section{Final remarks}\label{sec:final}

\begin{enumerate}
	\item Precrossed modules and crossed modules are the internal groups in the cartesian closed categories of reflexive graphs and of small categories, respectively. As explained in Remark~\ref{rem:crude}, our Corollary~\ref{KaluzhninCC} thus gives a Kaluzhnin--Krasner embedding for every extension of precrossed modules whose cokernel admits a section which is a morphism of reflexive graphs, which is the situation of~\cite[Theorem~3.11]{KKPCM}, and for every extension of crossed modules whose cokernel admits a section which is a functor. The latter case was left open in~\cite[Section~4.3]{KKPCM}, where it is shown that the method used there for precrossed modules would require a section which is a morphism of crossed modules.
	\item The category \(\Top\) is not cartesian closed, but Corollary~\ref{corol:KKalgemeenst} still applies to an extension of topological groups \(A\rker G\overset{p}{\rcoker} B\) such that the space \(B\) is exponentiable in \(\Top\)---that is, core-compact~\cite{TopologiesOnSpacesOfCon}; for instance, locally compact Hausdorff---and \(p\) admits a continuous section. Then \(G\) embeds into the wreath product \(A^B\rtimes B\), where \(A^B\) carries the exponential topology; see~\cite{TopGrp} for more on this case. The category of pseudotopological spaces, on the other hand, is cartesian closed, so Corollary~\ref{KaluzhninCC} gives a Kaluzhnin--Krasner embedding for every extension of internal groups in it whose cokernel admits a continuous section.
	\item Over a field \(\k\), cocommutative Hopf algebras are the internal groups in the category of cocommutative coalgebras over \(\k\), which is cartesian closed~\cite[Theorem~5.3]{Barr-Coalgebras}. Hence the category of cocommutative Hopf algebras over \(\k\) is \LACC\ by Gray's theorem~\cite[Proposition~5.3]{Gray1} (or by Corollary~\ref{cor:sufficientConditionLACC}), and Corollary~\ref{KaluzhninCC} embeds every \defn{coalgebra-split} extension of cocommutative Hopf algebras---one whose cokernel admits a section which is a morphism of coalgebras---into the wreath product \(A^B\rtimes B\), where \(B\) acts on \(A^B\) by right translation. This recovers the embedding part of the Kaluzhnin--Krasner theorem for cocommutative Hopf algebras~\cite[Theorem~A]{BST}, \cite[Theorem~A]{Bartholdi2026}, which moreover classifies these extensions.
	\item Lie algebras over a commutative ring form an \LACC\ category~\cite{GrayLie} (see also~\cite[Theorem~4.7]{GM-G}), and a Kaluzhnin--Krasner theorem holds for Lie algebras over a field~\cite[Theorem~3.1]{PRS}. Over a field of characteristic zero, the theorem of Cartier, Kostant, Milnor and Moore~\cite[Theorem~5.18]{Milnor-Moore}, \cite[Theorem~5.6.5]{Montgomery} identifies Lie algebras with connected cocommutative Hopf algebras, which are the internal groups in the category of connected cocommutative coalgebras. This category is pointed, hence not cartesian closed, but it is half-smash closed. Indeed, the terminal object of the category of cocommutative coalgebras over \(\k\) is \(\k\), so a pointed object in it is a cocommutative coalgebra \(C\) with a chosen group-like element~\(c\). Let \(C_c\) be the irreducible component of \(C\) which contains~\(c\): it is a connected coalgebra, and every irreducible subcoalgebra of \(C\) which contains \(c\) lies in \(C_c\)~\cite[Lemma~5.6.2]{Montgomery}. Since the image of a connected coalgebra under a morphism of coalgebras is connected~\cite[Corollary~5.3.5]{Montgomery}, every morphism of pointed coalgebras from a connected coalgebra to \((C,c)\) factors through~\(C_c\). Hence the connected cocommutative coalgebras form a coreflective subcategory of the category of pointed cocommutative coalgebras, with coreflector \((C,c)\mapsto C_c\). The category of cocommutative coalgebras is finitely complete: its terminal object is \(\k\), the product of two coalgebras is their tensor product~\cite[Proposition~5.1]{Barr-Coalgebras}, and the equaliser of two morphisms \(f\), \(g\colon C\to D\) is the sum of all subcoalgebras of \(C\) on which \(f\) and \(g\) agree, which is again a subcoalgebra of~\(C\). Hence the category of pointed cocommutative coalgebras is finitely complete, with finite limits computed as for coalgebras, and so is its coreflective subcategory of connected coalgebras: a finite limit of connected coalgebras is obtained by applying the coreflector to the corresponding limit of pointed coalgebras. In particular, the product of two connected coalgebras is still their tensor product, because the tensor product of two connected coalgebras is connected~\cite[Lemma~5.1.10]{Montgomery}. Therefore, the half-smash hom of two connected cocommutative coalgebras \(Y\) and \(Z\) is the coreflection of their half-smash hom \(Z^Y\) in the category of pointed cocommutative coalgebras, given by Lemma~\ref{lemma:CCPointedeSmash}: the irreducible component of \(Z^Y\) which contains its base point. So Corollary~\ref{KaluzhninCC} applies to connected cocommutative Hopf algebras. In characteristic zero, this gives the Kaluzhnin--Krasner theorem for Lie algebras, as in~\cite[Theorem~6.3]{Bartholdi2026}: the universal enveloping algebras of an extension \(\mathfrak{a}\rker\mathfrak{g}\rcoker\mathfrak{q}\) of Lie algebras form a coalgebra-split extension of Hopf algebras~\cite[Corollary~6.2]{Bartholdi2026}, the wreath product \(U(\mathfrak{a})\wr U(\mathfrak{q})\) of connected cocommutative Hopf algebras is \(U(\mathfrak{a}\wr\mathfrak{q})\)~\cite[Theorem~D and its proof]{Bartholdi2026}, and taking primitive elements turns the embedding of \(U(\mathfrak{g})\) into \(U(\mathfrak{a})\wr U(\mathfrak{q})\) into an embedding of \(\mathfrak{g}\) into \(\mathfrak{a}\wr\mathfrak{q}\).
	\item Other Kaluzhnin--Krasner theorems and results on \LACC\ have been obtained by different methods. For instance, the category \(\SolGp\) of solvable groups is \LACC, while the category of solvable groups of derived length at most~\(n\) is not~\cite{TopGrp}. A Kaluzhnin--Krasner theorem for Schreier extensions of monoids is proved in~\cite[Theorem~3.1]{DeBaecke-Monoids}, and an (S-LACC) property for monoids in~\cite[Proposition~4.4]{S-LACC}; of course, monoids are not internal groups.
	\item If \(\X\) is a finitely complete category such that \(T/\X\) is half-smash closed---in particular, if \(\X\) is cartesian closed---then \(\Gp(\X)\) is \LACC\ by Corollary~\ref{cor:sufficientConditionLACC}. For instance, since \(\Gp(\Top)\) is not \LACC~\cite{TopGrp}, the category \(T/\Top\) is not half-smash closed. On the other hand, \(\Gp(\X)\) may be \LACC\ when \(\X\) is not cartesian closed: the category \(\Gp\) is not cartesian closed, because it is pointed and non-trivial, while \(\Gp(\Gp)=\Ab\) is \LACC. However, \(\Gp\) is half-smash closed by Example~\ref{ex:halfsmash}~(2), and so is the category of connected cocommutative coalgebras over a field of characteristic zero in~(4), whose category of internal groups is equivalent to the \LACC\ category of Lie algebras. This leads to the following question: if \(\Gp(\X)\) is \LACC, is every internal group of \(\X\) half-smash exponentiable in~\(T/\X\)?
	\item Can the result of~\cite{GM-LACC} that no non-abelian variety of groups besides \(\Gp\) itself is \LACC{} somehow be extended to internal groups?
\end{enumerate}

\appendix
\section{The general case of Step~3}\label{app:step3}
We write out Step~3 of the proof of Theorem~\ref{theo:KKforhalf} in terms of morphisms, by translating the computation in terms of elements given there. In the notation of that proof, we prove that \(\phi_G\colon G\to [B,A]\rtimes B\) is a morphism of internal groups.

Recall from the paragraph after Definition~\ref{def:internalgroup} that, for any object \(U\) of \(\X\), the set \(\Hom_{\X}(U,G)\) is a group, with multiplication \(f\cdot f'=m_G\circ(f,f')\), unit \(0_{U,G}\) and inverses \(f^{-1}=\inv_G\circ f\), and that composing with a morphism on the right, or with a morphism of internal groups on the left, preserves products. In this notation, the definition~\eqref{equation:psi'} of \(\psi_G'\) amounts to
\begin{equation}\label{eq:psiGproduct}
	\psi_G'=(s\circ \pi_2)\cdot \pi_1\cdot \bigl(s\circ m_B\circ(\pi_2,p\circ \pi_1)\bigr)^{-1}
\end{equation}
in the group \(\Hom_{\X}(G\times B,G)\).

We have to prove that \(\phi_G\circ m_G=m_{[B,A]\rtimes B}\circ(\phi_G\times \phi_G)\). For the second components this is clear, since \(p\circ m_G=m_B\circ(p\times p)\). For the first components, by~\eqref{eq:semidirect}, we need that
\begin{equation}\label{eq:phiGmult}
	\phi_G'\circ m_G=m_{[B,A]}\circ\bigl(\phi_G'\circ \pi_1,\alpha_{[B,A]}\circ(\phi_G'\circ \pi_2,p\circ \pi_1)\bigr)
\end{equation}
as morphisms \(G\times G\to [B,A]\). By Lemma~\ref{lemma:halfsmashadjunction}, it suffices to prove this after applying \(\eval\circ(-\times 1_B)\). We write \(\pi_1\), \(\pi_2\) and \(\pi_3\) for the projections of \(G\times G\times B\). For the left-hand side of~\eqref{eq:phiGmult} we find, by~\eqref{equation:diaphiA},
\[
	\eval\circ\bigl((\phi_G'\circ m_G)\times 1_B\bigr)=\psi_G\circ(m_G\times 1_B).
\]
For the right-hand side we use~\eqref{eq:multBX}, then~\eqref{eq:actBX}, and each time~\eqref{equation:diaphiA}, which gives
\begin{align*}
	 & m_A\circ\bigl(\eval\circ(\phi_G'\circ \pi_1,\pi_3),\eval\circ(\alpha_{[B,A]}\times 1_B)\circ(\phi_G'\circ \pi_2,p\circ \pi_1,\pi_3)\bigr) \\
	 & \qquad=m_A\circ\bigl(\psi_G\circ(\pi_1,\pi_3),\psi_G\circ(\pi_2,m_B\circ(\pi_3,p\circ \pi_1))\bigr).
\end{align*}
So we have to prove that
\begin{equation}\label{eq:psiGcocycle}
	\psi_G\circ(m_G\times 1_B)=m_A\circ\bigl(\psi_G\circ(\pi_1,\pi_3),\psi_G\circ(\pi_2,m_B\circ(\pi_3,p\circ \pi_1))\bigr),
\end{equation}
which in terms of elements says that \(\psi_G(gg',b)=\psi_G(g,b)\,\psi_G(g',b\,p(g))\). Since \(j\) is a monomorphism and a morphism of internal groups, and \(j\circ \psi_G=\psi_G'\), Equation~\eqref{eq:psiGcocycle} is equivalent to
\[
	\psi_G'\circ(m_G\times 1_B)=\bigl(\psi_G'\circ(\pi_1,\pi_3)\bigr)\cdot\bigl(\psi_G'\circ(\pi_2,m_B\circ(\pi_3,p\circ \pi_1))\bigr)
\]
in the group \(\Hom_{\X}(G\times G\times B,G)\). Consider the following elements of this group:
\[
	u\coloneq s\circ \pi_3,\qquad v\coloneq s\circ m_B\circ(\pi_3,p\circ \pi_1),\qquad w\coloneq s\circ m_B\circ\bigl(m_B\circ(\pi_3,p\circ \pi_1),p\circ \pi_2\bigr);
\]
in terms of elements, \(u=s(b)\), \(v=s(b\,p(g))\) and \(w=s(b\,p(g)p(g'))\). By~\eqref{eq:psiGproduct},
\begin{align*}
	\psi_G'\circ(\pi_1,\pi_3)                        & =u\cdot \pi_1\cdot v^{-1},              \\
	\psi_G'\circ(\pi_2,m_B\circ(\pi_3,p\circ \pi_1)) & =v\cdot \pi_2\cdot w^{-1},              \\
	\psi_G'\circ(m_G\times 1_B)                      & =u\cdot (\pi_1\cdot \pi_2)\cdot w^{-1},
\end{align*}
where for the last equality we use that \(p\circ m_G\circ(\pi_1,\pi_2)=m_B\circ(p\circ \pi_1,p\circ \pi_2)\) and that \(m_B\) is associative. Equation~\eqref{eq:psiGcocycle} follows, because
\[
	(u\cdot \pi_1\cdot v^{-1})\cdot(v\cdot \pi_2\cdot w^{-1})=u\cdot \pi_1\cdot \pi_2\cdot w^{-1}.
\]

\section*{Acknowledgements}

We thank James Gray for interesting conversations and Mark Sioen for guidance.

\section*{Use of generative AI}
The results and overall approach of this paper are the authors' own, except for the key insight that the category of connected cocommutative coalgebras is half-smash closed, which first arose in a conversation between Anthropic's Claude Fable 5.1 and the second author, and led to the subsequent development of the half-smash framework. Generative AI tools in the form of Anthropic's Claude Fable 5.2 and Claude Opus 5.5 were then used to assist in revising and restructuring a draft written by the first author, with the aim of improving its presentation, while upgrading it to that more general framework: here, Claude was used to restructure the text, to harmonise notation and conventions, to streamline proofs, to align the bibliography and to check references against the sources. The authors checked all mathematical content, reviewed and edited all suggestions, and take full responsibility for the content of this article.

\bibliographystyle{amsplain-nodash-init-nosentcase}
\bibliography{biblio}

\providecommand{\bysame}{\leavevmode\hbox to3em{\hrulefill}\thinspace}
\providecommand{\MR}{\relax\ifhmode\unskip\space\fi MR }
\providecommand{\MRhref}[2]{%
  \href{http://www.ams.org/mathscinet-getitem?mr=#1}{#2}
}
\providecommand{\href}[2]{#2}
\begin{thebibliography}{10}

\bibitem{Barr-Coalgebras}
M.~Barr, \emph{Coalgebras over a commutative ring}, J.~Algebra \textbf{32}
  (1974), 600--610.

\bibitem{Bartholdi2026}
L.~Bartholdi, \emph{Wreath products of cocommutative {H}opf algebras}, preprint
  \texttt{arXiv:1407.3835v2}, 2026.

\bibitem{BST}
L.~Bartholdi, O.~Siegenthaler, and T.~Trimble, \emph{Wreath products of
  cocommutative {H}opf algebras}, preprint \texttt{arXiv:1407.3835v1}, 2014.

\bibitem{malhomsem}
F.~Borceux and D.~Bourn, \emph{Mal'cev, protomodular, homological and
  semi-abelian categories}, Mathematics and its Applications, vol. 566, Kluwer
  Academic Publishers, Dordrecht, 2004.

\bibitem{BJK}
F.~Borceux, G.~Janelidze, and G.~M. Kelly, \emph{Internal object actions},
  Comment. Math. Univ. Carolinae \textbf{46} (2005), no.~2, 235--255.

\bibitem{Bourn:Dual-topos}
D.~Bourn, \emph{Protomodular aspect of the dual of a topos}, Adv.~Math.
  \textbf{187} (2004), no.~1, 240--255.

\bibitem{Bourn-Janelidze:Semidirect}
D.~Bourn and G.~Janelidze, \emph{Protomodularity, descent, and semidirect
  products}, Theory Appl. Categ. \textbf{4} (1998), no.~2, 37--46.

\bibitem{Smash}
A.~Carboni and G.~Janelidze, \emph{Smash product of pointed objects in
  lextensive categories}, J.~Pure Appl.~Algebra \textbf{183} (2003), no.~1--3,
  27--43.

\bibitem{acc}
A.~S. Cigoli, J.~R.~A. Gray, and T.~Van~der Linden, \emph{Algebraically
  coherent categories}, Theory Appl. Categ. \textbf{30} (2015), no.~54,
  1864--1905.

\bibitem{KKPCM}
M.~Culot and B.~S. Deval, \emph{{K}aluzhnin--{K}rasner embedding of precrossed
  modules}, preprint \texttt{arXiv:2607.18131}, 2026.

\bibitem{DeBaecke-Monoids}
L.~De~Baecke, \emph{{K}aluzhnin--{K}rasner embedding theorem for monoids},
  preprint \texttt{arXiv:2607.11361}, 2026.

\bibitem{TopGrp}
L.~De~Baecke, D.~Forsman, M.~Sioen, and T.~Van~der Linden, \emph{Wreath
  products and algebraic exponentiability of topological groups}, in
  preparation, 2026.

\bibitem{BXTkrasner}
B.~S. Deval, X.~Garc{\'{\i}}a-Mart{\'{\i}}nez, and T.~Van~der Linden, \emph{A
  universal {Kaluzhnin}--{Krasner} embedding theorem}, Proc. Amer. Math. Soc.
  \textbf{152} (2024), no.~12, 5039--5053.

\bibitem{EilenbergMoore1965}
S.~Eilenberg and J.~C. Moore, \emph{Adjoint functors and triples}, Illinois J.
  Math. \textbf{9} (1965), no.~3, 381--398.

\bibitem{TopologiesOnSpacesOfCon}
M.~Escard{\'o} and R.~Heckmann, \emph{Topologies on spaces of continuous
  functions}, Topology Proc. \textbf{26} (2002), no.~2, 545--564.

\bibitem{FaulWeak}
P.~F. Faul, \emph{A characterization of weakly {S}chreier extensions of
  monoids}, J.~Pure Appl.\ Algebra \textbf{225} (2021), no.~2, Paper No.
  106489, 18.

\bibitem{GM-LACC}
X.~Garc\'{\i}a-Mart\'{\i}nez, \emph{Locally algebraically cartesian closed
  varieties of groups}, preprint \texttt{arXiv:2612.40062}, 2026.

\bibitem{GM-G}
X.~Garc{\'\i}a-Mart{\'\i}nez and J.~R.~A. Gray, \emph{Algebraic exponentiation
  for {L}ie algebras}, Theory Appl.\ Categ. \textbf{36} (2021), no.~11,
  288--305.

\bibitem{GM-VdL3}
X.~Garc{\'\i}a-Mart{\'\i}nez and T.~Van~der Linden, \emph{A characterisation of
  {L}ie algebras via algebraic exponentiation}, Adv.~Math. \textbf{341} (2019),
  92--117.

\bibitem{GrayPhD}
J.~R.~A. Gray, \emph{Algebraic exponentiation in general categories}, Ph.D.
  thesis, University of Cape Town, 2010.

\bibitem{GrayLie}
J.~R.~A. Gray, \emph{Algebraic exponentiation for categories of {L}ie
  algebras}, {J.~Pure} Appl. Algebra \textbf{216} (2012), no.~8--9, 1964--1967.

\bibitem{Gray1}
J.~R.~A. Gray, \emph{Algebraic exponentiation in general categories}, Appl.\
  Categ.\ Structures \textbf{20} (2012), no.~6, 543--567.

\bibitem{Actions}
M.~Hartl and B.~Loiseau, \emph{On actions and strict actions in homological
  categories}, Theory Appl.~Categ. \textbf{27} (2013), no.~15, 347--392.

\bibitem{Janelidze-Marki-Tholen}
G.~Janelidze, L.~M{\'a}rki, and W.~Tholen, \emph{Semi-abelian categories},
  J.~Pure Appl. Algebra \textbf{168} (2002), no.~2--3, 367--386.

\bibitem{KKThm}
M.~Krasner and L.~Kaloujnine, \emph{Produit complet des groupes de permutations
  et probl\`eme d'extension de groupes. {II}}, Acta Sci. Math. (Szeged)
  \textbf{14} (1951), 39--66.

\bibitem{MacLane}
S.~{Mac\,Lane}, \emph{Categories for the Working Mathematician}, second ed.,
  Grad. Texts in Math., vol.~5, Springer, 1998.

\bibitem{MM-NC}
S.~Mantovani and G.~Metere, \emph{Normalities and commutators}, J.~Algebra
  \textbf{324} (2010), no.~9, 2568--2588.

\bibitem{MF-PhD}
N.~Martins-Ferreira, \emph{Low-dimensional internal categorical structures in
  weakly {M}al'cev sesquicategories}, Ph.D. thesis, University of Cape Town,
  2008.

\bibitem{BM-FMS}
N.~Martins-Ferreira, A.~Montoli, and M.~Sobral, \emph{Semidirect products and
  crossed modules in monoids with operations}, J.~Pure Appl.\ Algebra
  \textbf{217} (2013), no.~2, 334--347.

\bibitem{S-LACC}
N.~Martins-Ferreira, A.~Montoli, and M.~Sobral, \emph{On some
  categorical-algebraic conditions in {\(S\)}-protomodular categories}, Log.
  Methods Comput. Sci. \textbf{13} (2017), no.~3, Paper No. 18, 11.

\bibitem{Milnor-Moore}
J.~W. Milnor and J.~C. Moore, \emph{On the structure of {H}opf algebras}, Ann.
  of Math. (2) \textbf{81} (1965), no.~2, 211--264.

\bibitem{Montgomery}
S.~Montgomery, \emph{Hopf algebras and their actions on rings}, CBMS Regional
  Conference Series in Mathematics, vol.~82, Amer. Math. Soc., Providence, RI,
  1993.

\bibitem{Patchkoria}
A.~Patchkoria, \emph{Crossed semimodules and {S}chreier internal categories in
  the category of monoids}, Georgian Math.\ J. \textbf{5} (1998), no.~6,
  575--581.

\bibitem{PRS}
V.~M. Petrogradsky, {\relax Yu}.~P. Razmyslov, and E.~O. Shishkin, \emph{Wreath
  products and {K}aluzhnin--{K}rasner embedding for {L}ie algebras}, Proc.
  Amer. Math. Soc. \textbf{135} (2007), no.~3, 625--636.

\bibitem{TVdL-Brno-Talk}
T.~Van~der Linden, \emph{A {K}aluzhnin--{K}rasner embedding theorem for
  non-associative algebras?}, Lecture at the International Category Theory
  Conference CT2025, Brno, 2025.

\end{thebibliography}
\end{document}